\documentclass[11pt,reqno]{amsart}
\usepackage[letterpaper, portrait, margin=1in, headheight=0pt]{geometry}
\usepackage{mathtools}
\usepackage{enumerate}
\usepackage{amsmath,amsthm,amssymb,amsfonts}
\usepackage{lineno} 
\usepackage{hyperref}
\usepackage[normalem]{ulem}
\usepackage{xcolor}
\usepackage{tikz}
\usepackage{tikz-cd}
\usetikzlibrary{calc, positioning, fit, shapes.misc}
\usepackage{subcaption}
\usepackage{blkarray}

\newtheorem{thm}{Theorem}[section]
\newtheorem{cor}[thm]{Corollary}

\newtheorem{prop}[thm]{Proposition}
\newtheorem{lem}[thm]{Lemma}

\newtheorem{rmk}[thm]{Remark}

\newtheorem{exam}[thm]{Example}

\theoremstyle{definition}
\newtheorem{defi}[thm]{Definition}

\tikzstyle{vertex} = [fill,shape=circle,node distance=80pt]
\tikzstyle{edge} = [fill,opacity=.5,fill opacity=.5,line cap=round, line join=round, line width=50pt]
\tikzstyle{elabel} =  [fill,shape=circle,node distance=30pt]
\pgfdeclarelayer{background}
\pgfsetlayers{background,main}

\title[The Simplicial Chromatic Polynomial: Hypergraphs, Matchings, and Categorifications]{The Simplicial Chromatic Polynomial: Hypergraphs, Matchings, and Categorifications}
\author{Jai Aslam}

\author{Benjamin Erickson}
\address{Department of Mathematics\\
North Carolina State University\\
Raleigh, NC}
\email{bericks2@ncsu.edu}

\author{Radmila Sazdanovi\'{c}}
\address{Department of Mathematics\\
North Carolina State University\\
Raleigh, NC}
\email{rsazdan@ncsu.edu}

\date{\today}

\begin{document}
\maketitle

\begin{abstract}
The simplicial chromatic polynomial admits several complementary interpretations through hypergraphs, configuration spaces, state-sum cohomology, coloring complexes, and matchings. For a simplicial complex $S$, the polynomial is the chromatic polynomial of the clutter $\mathcal{G}_S$ of minimal nonfaces, and the associated simplicial configuration space agrees with the hypergraph configuration space of $\mathcal{G}_S$. The reduced simplicial state-sum theory likewise identifies with hypergraph chromatic cohomology. An alternative  face-partition description yields a positive falling-factorial expansion, which in dimension one recovers the matching numbers of a graph. The simplicial coloring complex and coloring ideal are also identified with the corresponding hypergraph constructions, providing a unified framework for the polynomial, its categorifications, and its matching-theoretic expansion.
\end{abstract}

\section{Introduction}

Categorification replaces a polynomial invariant by a graded algebraic or topological object whose Euler characteristic recovers the original polynomial. Following Khovanov's categorification of the Jones polynomial \cite{khovanov1999categorification}, graph-theoretic examples include the chromatic polynomial \cite{HGR2005,HGRArb2005}, the Tutte polynomial \cite{jasso2006categorification}, and the chromatic symmetric function \cite{sazdanovic2018categorification,chandler2023strength}. A general framework for state-sum categorification appears in \cite{chandler2019thin}.

The chromatic polynomial also has geometric realizations. Eastwood and Huggett \cite{eastwood2007euler} recover its evaluations from Euler characteristics of graph configuration spaces, while Baranovsky and Sazdanovi\'{c} \cite{baranovsky2012graph}, using the Bendersky--Gitler construction \cite{bendersky1991cohomology}, relate these spaces to chromatic cohomology by a spectral sequence. Cooper--de Silva--Sazdanovi\'{c} \cite{CDS2019} extended configuration spaces to simplicial complexes and introduced the simplicial chromatic polynomial $\chi_c(S,t).$

Our organizing observation is that the simplicial constructions are controlled by minimal nonfaces. For a simplicial complex $S$ on $V$, let $\mathcal G_S=(V,\operatorname{mnf}(S))$ be its minimal-nonface hypergraph. Every nonface contains a minimal nonface, and $\tau\subseteq\sigma$ implies $D_\sigma\subseteq D_\tau$, where $D_\sigma$ is the diagonal on which the coordinates indexed by $\sigma$ coincide. Thus the coloring conditions and deleted diagonals give
$
\chi_c(S,t)=\chi_{\mathcal G_S}(t),
 $ $M_S=M_{\mathcal G_S}.
$

We construct hypergraph chromatic cohomology from an internally graded, strictly commutative algebra $\mathcal A$. A state $T\subseteq E(\mathcal G)$ contributes $\mathcal A^{\otimes k(T)}$, where $k(T)$ counts the components of the spanning subhypergraph; the differential multiplies the factors merged by an added hyperedge. Edge-labelled contraction yields a deletion--contraction short exact sequence. Cancellation of nonminimal nonfaces then gives
$
H_{\mathcal A}^*(S)\cong H_{\mathcal A}^*(\mathcal G_S).
$

For a hypergraph $\mathcal G=(V,E)$ and a manifold $M$, put $n=|V|$, $D_{\mathcal G}=\bigcup_{e\in E}D_e$, and $M_{\mathcal G}=M^V\setminus D_{\mathcal G}$. We establish geometric deletion--contraction sequences and, for every positive integer $t$,
$
\chi\bigl((\mathbb{CP}^{t-1})_{\mathcal G}\bigr)=\chi_{\mathcal G}(t).
$
Under the hypotheses of Theorem~\ref{thm:BG-SS}, the hypergraph cochain complex with coefficients $\mathcal A=H^*(M;R)$ and Koszul signs is the $E_1$-page of a spectral sequence converging to
$
H_c^*(M_{\mathcal G};R)\cong H^*(M^V,D_{\mathcal G};R).
$
If $M$ is additionally $R$-oriented of dimension $m$, the abutment in total degree $s$ identifies with $H_{mn-s}(M_{\mathcal G};R)$.

Coloring ideals and complexes give a complementary algebraic interpretation \cite{steingrimsson2001coloring,BRENTI1998,HERZOG1998,breuer2012hypergraph}. We identify the simplicial coloring complex with that of $\mathcal G_S$ and show that its coloring ideal satisfies
$
\operatorname{HF}_{K_S}(d)=\chi_c(S,d+1).
$
For certain families, Park \cite{park2022simplicial} gives a related description through normalized Hilbert--Poincar\'e series of auxiliary Stanley--Reisner rings.

The forbidden-set description has a complementary formulation in terms of allowed faces. Let $\Pi_S$ be the partitions of $V$ into faces of $S$. Theorem~\ref{thm:face-partition-sum} gives
$
\chi_c(S,t)=\sum_{\pi\in\Pi_S}(t)_{|\pi|},
$ with $(t)_r=t(t-1)\cdots(t-r+1).
$
Equivalently, let $\mathcal F_{>1}(S)$ be the hypergraph of non-singleton faces, and let   $w(\mathcal M)=\sum_{\sigma\in\mathcal M}(|\sigma|-1)$ for a matching $\mathcal M$. Proposition~\ref{prop:15} yields
$
\chi_c(S,t)= \displaystyle 
\sum_{\mathcal M\in\operatorname{Match}(\mathcal F_{>1}(S))}
(t)_{|V|-w(\mathcal M)}.
$
For a graph $S$ on $n$ vertices, regarded as a simplicial complex of dimension at most one, this becomes
$
\chi_c(S,t)=\sum_{r\ge0}m_r(S)(t)_{n-r},
$
where $m_r(S)$ counts its $r$-edge matchings, see Corollary~\ref{thm:graph-matching-numbers}. Thus $\chi_c(S,t)$ determines the entire matching sequence, including the matching number and the number of perfect matchings.

Finally, the integral $A_2$-rigidity theorem for graphs \cite{lowrance2017chromatic} does not extend to hypergraphs. We exhibit two simplicial complexes with the same chromatic polynomial but different integral $A_2$-chromatic cohomology, where $A_2=\mathbb Z[x]/(x^2)$. Their configuration spaces in $\mathbb{CP}^1$ also have different compactly supported integral cohomology, see (Proposition~\ref{prop:integral-a2-counterexample} and Corollary~\ref{cor:cp1-integral-counterexample}).

Section \ref{sec:background} reviews the background. Sections \ref{sec:ChromHyper} and \ref{sec:hypergraph-configuration-spaces} develop hypergraph chromatic cohomology, configuration spaces, and their spectral sequence. Section \ref{sec:comparison-simplicial} proves the simplicial comparisons and matching formulas; Section \ref{sec:simplicial-coloring-complex} treats coloring complexes and ideals. Section~\ref{sec:future} presents the integral counterexamples and questions about broken-circuit models and the homological meaning of the matching expansion. \\

\textbf{AI declaration}: ChatGPT-6.2 Astra assisted with the proofreading and polishing process. We are responsible for the mathematical statements and for verifying the theoretical and computational inputs.
\section{
    Background
}\label{sec:background}

\subsection{Preliminaries and Definitions}

We begin with the requisite basic definitions.

\begin{defi}
A \textbf{graph} $G=(V,E)$ is a finite simple undirected graph, with finite vertex set $V$ and edge set $E\subseteq \binom{V}{2}$. We write $V(G)$ and $E(G)$ when it is useful to emphasize the graph.
\end{defi}

Graphs are frequently studied through proper colorings and the related chromatic number and chromatic polynomial.

\begin{defi}[\cite{birkhoff1912determinant}]
Let $G=(V,E)$ be a graph. A \textbf{proper coloring} of $G$ with $k$ colors is a function $c\colon V\to [k]$ such that $c(v_i)\neq c(v_j)$ for every $\{v_i,v_j\}\in E$.
\end{defi}

The chromatic polynomial of a graph counts the proper colorings of a graph.

\begin{defi}[\cite{birkhoff1912determinant}]
Let $G=(V,E)$ be a graph. The \textbf{chromatic polynomial} $\chi_G(t)$ is the unique polynomial such that, for every positive integer $t$, $\chi_G(t)$ is the number of proper colorings of $G$ with $t$ colors.
\end{defi}

A graph may be regarded as a one-dimensional simplicial complex. We will also use hypergraphs, which generalize graphs by allowing edges of arbitrary cardinality. The relation between simplicial complexes and hypergraphs that is most important here is the correspondence between simplicial complexes and clutters via minimal nonfaces.

\begin{defi}
A \textbf{simplicial complex} on a finite vertex set $V$ is a collection $S\subseteq 2^V$ that is closed under taking subsets and whose vertex set is $V$.
\end{defi}

Simplicial complexes are determined by their maximal faces, or facets. They are also determined by their minimal nonfaces.

\begin{defi}[\cite{miller2004combinatorial}]
Let $S$ be a simplicial complex on vertex set $V$. A subset $F\subseteq V$ is called a \textbf{minimal nonface} of $S$ if $F\notin S$ and every proper subset of $F$ is a face of $S$.
\end{defi}

The Stanley--Reisner ideal and hence the Stanley--Reisner ring of a simplicial complex $S$ are defined in terms of the nonfaces of $S$.

\begin{defi}
Let $\mathbf{k}$ be a field and let $S$ be a simplicial complex on $[n]$. The \textbf{Stanley--Reisner ideal} of $S$ is
$
I_S=(x_{i_1}\cdots x_{i_j}:\{i_1,\ldots,i_j\}\notin S)\subseteq \mathbf{k}[x_1,\ldots,x_n].
$
Equivalently, $I_S$ is generated by the square-free monomials corresponding to the minimal nonfaces of $S$.
\end{defi}

\begin{defi}\label{def:stanley-reisner}
Let $\mathbf{k}$ be a field and let $S$ be a simplicial complex on $[n]$. The \textbf{Stanley--Reisner ring} of $S$ is $\mathbf{k}[x_1,\ldots,x_n]/I_S$.
\end{defi}

For the chain-level deletion--contraction constructions below it is convenient to allow edge labels. Thus, formally, a hypergraph $\mathcal G$ consists of a finite vertex set $V$, a finite edge-indexing set $E$, and an incidence map
$
\iota\colon E\longrightarrow 2^V\setminus\{\varnothing\}.
$
We usually suppress $\iota$ and write an edge label $e\in E$ also for its incident vertex set $\iota(e)$. When $\iota$ is injective, this is the usual notion of a hypergraph as a set of subsets of $V$. The edge-labelled convention only matters when contraction creates parallel copies of the same hyperedge.

\begin{defi}[\cite{bretto2013hypergraph}]
A \textbf{hypergraph} $\mathcal G=(V,E)$ is a finite vertex set together with a finite family of nonempty subsets of $V$, called \textbf{hyperedges}. Unless otherwise stated, we identify an edge label with its incident vertex set.
\end{defi}

\begin{defi}
A hypergraph $\mathcal G=(V,E)$ is a \textbf{clutter} if its hyperedges are pairwise incomparable under inclusion; equivalently, there are no distinct $e,e'\in E$ with $e'\subseteq e$. In particular, a clutter has no parallel hyperedges.
\end{defi}

For the bijection with simplicial complexes on a fixed vertex set, we consider clutters with no singleton hyperedges; this condition is automatic for the minimal-nonface hypergraph $\mathcal G_S$ of a simplicial complex $S$.

 Clutters of this form are naturally identified with simplicial complexes through independence complexes.

\begin{defi}
Let $\mathcal G=(V,E)$ be a hypergraph. Its \textbf{independence complex} is
$
\Delta(\mathcal G)
=
\{\sigma\subseteq V: e\nsubseteq \sigma\text{ for every }e\in E\}.
$
The faces of $\Delta(\mathcal G)$ are precisely the independent vertex sets of $\mathcal G$.
\end{defi}

For a general hypergraph, the minimal nonfaces of $\Delta(\mathcal G)$ are precisely the inclusion-minimal hyperedges of $\mathcal G$. Hence they are exactly the hyperedges of $\mathcal G$ when $\mathcal G$ is a clutter. Consequently, passing from a hypergraph to its inclusion-minimal hyperedges does not change its independence complex.

\begin{defi}
Given a simplicial complex $S$ on vertex set $V$, let $\mathcal G_S$ denote the unique clutter on $V$ whose hyperedges are the minimal nonfaces of $S$. We call $\mathcal G_S$ the \textbf{minimal-nonface hypergraph} of $S$. Then
$
\Delta(\mathcal G_S)=S.
$
\end{defi}

In terms of the Stanley--Reisner ideal, the hyperedges of $\mathcal G_S$ index the minimal square-free monomial generators of $I_S$.

For $E'\subseteq E(\mathcal G)$, write $[\mathcal G:E']$ for the spanning subhypergraph with vertex set $V(\mathcal G)$ and edge set $E'$. Two vertices are in the same connected component of a hypergraph if they are equivalent under the equivalence relation generated by the condition that two vertices lie in a common hyperedge. Isolated vertices are components. We write $k(E')$ for the number of connected components of $[\mathcal G:E']$.

In graph theory the chromatic polynomial $\chi_G(t)$ counts proper colorings. There is an analogous chromatic polynomial for hypergraphs, reducing to the usual graph chromatic polynomial when every hyperedge has cardinality two.

\begin{defi}
Let $\mathcal G=(V,E)$ be a hypergraph. A \textbf{proper coloring} of $\mathcal G$ with $k$ colors is a function $c\colon V\to [k]$ such that, for every hyperedge $F\in E$, there exist vertices $v_1,v_2\in F$ with $c(v_1)\neq c(v_2)$. Equivalently, no hyperedge is monochromatic.
\end{defi}

Hereafter, we refer to proper colorings simply as colorings.

\begin{defi}[\cite{helgason1974aspects}]
Let $\mathcal G$ be a hypergraph. The \textbf{chromatic polynomial} $\chi_{\mathcal G}(t)$ is the polynomial such that, for every positive integer $t$, $\chi_{\mathcal G}(t)$ is the number of proper colorings of $\mathcal G$ with $t$ colors.
\end{defi}

The state-sum formula for $\chi_{\mathcal G}$ follows directly from inclusion--exclusion; compare \cite{TOMESCU1998}.

\begin{prop}\label{prop:hypergraph-state-sum}
Let $\mathcal G=(V,E)$ be a hypergraph. Then
$
\chi_{\mathcal G}(t)
=
\sum_{s\subseteq E}(-1)^{|s|}t^{k(s)}.
$
\end{prop}

\begin{proof}
For each edge $e\in E$, let $A_e$ be the set of colorings for which $e$ is monochromatic. If $s\subseteq E$, then a coloring lies in $\bigcap_{e\in s}A_e$ exactly when it is constant on each connected component of the spanning subhypergraph $[\mathcal G:s]$. Hence
$
\left|\bigcap_{e\in s}A_e\right|=t^{k(s)}.
$
The result follows from inclusion--exclusion.
\end{proof}

We next fix the deletion and contraction conventions used throughout the paper. Let $F\in E(\mathcal G)$. The deletion $\mathcal G-F$ is obtained by deleting the edge label $F$. For contraction, let
$
q_F\colon V(\mathcal G)\longrightarrow V(\mathcal G/F)
$
identify all vertices of $F$ to a single vertex $v_F$ and fix all other vertices. The edge set of $\mathcal G/F$ is the labelled set $E(\mathcal G)\setminus\{F\}$, with incidence set of an edge $e\neq F$ given by $q_F(e)$. Distinct edges remain distinct even if their images under $q_F$ coincide. Thus contraction may create parallel hyperedges. Parallel copies impose the same coloring condition and therefore do not change the chromatic polynomial, but retaining their labels is essential for the cube-of-states deletion--contraction sequence used later.

The chromatic polynomial of a hypergraph satisfies deletion--contraction.

\begin{thm}[\cite{jones1978some}]
Let $\mathcal G$ be a hypergraph and let $F\in E(\mathcal G)$. With the contraction convention above,
$
\chi_{\mathcal G}(t)
=
\chi_{\mathcal G-F}(t)-\chi_{\mathcal G/F}(t).
$
\end{thm}

Finally, we will use the falling-factorial notation
$
(t)_r=t(t-1)\cdots(t-r+1),\qquad (t)_0=1.
$

\subsection{Chromatic Graph Cohomology}

In \cite{HGR2005}, the chromatic polynomial of a graph is lifted to a bigraded cohomology theory in two equivalent ways. The first uses a cube-of-resolutions construction analogous to Khovanov's construction, while the second uses enhanced states. In \cite{HGRArb2005}, chromatic graph cohomology was extended from $\mathbb Z[x]/(x^2)$ to a more general class of algebras. For brevity, we recall the enhanced-state construction over $\mathbb Z[x]/(x^2)$.

The construction requires an ordering of the edges of $G=(V,E)$ but it is independent of this choice.

\begin{defi}[\cite{HGR2005}]
An \textbf{enhanced state} of $G$ is a pair $S=(s,\ell)$, where $s\subseteq E$ and $\ell$ assigns either $1$ or $x$ in $\mathbb Z[x]/(x^2)$ to each connected component of the spanning subgraph $[G:s]$.
\end{defi}

For an enhanced state $S=(s,\ell)$, define $i(S)=|s|$ and let $j(S)$ be the number of connected components of $[G:s]$ labeled $x$ by $\ell$.

\begin{defi}[\cite{HGR2005}]
Given $G$, define $ C^{i,j}(G)
=\operatorname{Span}_{\mathbb Z}
\langle S:S\text{ is an enhanced state with }i(S)=i,\ j(S)=j\rangle.$
\end{defi}

To define the differential, let $n_s(e)$ denote the number of edges in $s$ that precede $e$ in the chosen ordering. Given $S=(s,\ell)$ and $e\in E\setminus s$, set $s_e=s\cup\{e\}$. If adding $e$ does not merge two connected components, the labels are unchanged. If $e$ merges two components with labels $a,b\in\{1,x\}$, the new component receives the product $ab$ in $\mathbb Z[x]/(x^2)$; if this product is zero, the corresponding enhanced state is declared to be zero. Denote the resulting enhanced state by $S_e$.

\begin{defi}[\cite{HGR2005}]
The differential $d\colon C^{i,j}(G)\to C^{i+1,j}(G)$ is defined by
$$d(S)=\sum_{e\in E\setminus s}(-1)^{n_s(e)}S_e.$$
\end{defi}

It is shown in \cite{HGR2005} that $d^2=0$ and that the resulting cohomology is independent of the chosen ordering of the edges.

The deletion--contraction short exact sequence in chromatic graph cohomology is obtained by splitting the cube of states according to whether a fixed edge $e$ is present. States not containing $e$ are precisely states of $G-e$, while states containing $e$ correspond, after removing $e$, to states of $G/e$ with a cohomological degree shift. Thus \cite{HGR2005} gives a short exact sequence of cochain complexes
$0 \rightarrow C^{i-1,j}(G/e) \stackrel{\alpha}\longrightarrow  C^{i,j}(G) \stackrel{\beta}\longrightarrow C^{i,j}(G-e)  \longrightarrow 0.$

Consequently there is a long exact sequence in cohomology whose relevant portion is
$$\cdots\longrightarrow H^{i-1,j}(G/e)
\longrightarrow H^{i,j}(G)
\longrightarrow H^{i,j}(G-e)
\longrightarrow H^{i,j}(G/e)
\longrightarrow H^{i+1,j}(G)
\longrightarrow\cdots.$$
This is the chain-level categorification of the graph deletion--contraction relation.

\subsection{Graph Configuration Spaces}

Eastwood and Huggett introduced graph configuration spaces in \cite{eastwood2007euler}, generalizing ordinary configuration spaces. Let $M$ be an $m$-dimensional manifold and let $G=(V,E)$ be a graph with $V=\{v_1,\ldots,v_n\}$. For an edge $e=\{v_i,v_j\}$ define
$
D_e=\{(x_1,\ldots,x_n)\in M^n:x_i=x_j\}.
$

\begin{defi}[\cite{eastwood2007euler}]
The \textbf{graph configuration space} of $G$ in $M$ is
$
M_G=M^n\setminus\bigcup_{e\in E}D_e.
$
\end{defi}

The basic geometric tool is the Leray, or Thom--Gysin, long exact sequence. If $A$ is a closed submanifold of a manifold $B$, with orientable normal bundle of codimension $r$, then there is a long exact sequence
$
\cdots\longrightarrow H_i(B\setminus A)
\longrightarrow H_i(B)
\longrightarrow H_{i-r}(A)
\longrightarrow H_{i-1}(B\setminus A)
\longrightarrow\cdots.
$
There is also a compactly supported cohomology version
$
\cdots\longrightarrow H_c^i(B\setminus A)
\longrightarrow H_c^i(B)
\longrightarrow H_c^i(A)
\longrightarrow H_c^{i+1}(B\setminus A)
\longrightarrow\cdots.
$

For a fixed edge $f\in E(G)$, take
$
B=M_{G-f},\qquad A=B\cap D_f.
$
Then $B\setminus A=M_G$ and $A\cong M_{G/f}$. Eastwood and Huggett use this geometry to obtain the deletion--contraction relation for graph configuration spaces and, more generally, prove that for a closed orientable manifold $M$,
$
\chi(M_G)=\chi_G\bigl(\chi(M)\bigr).
$
In particular, since $\chi(\mathbb{CP}^{t-1})=t$ for every positive integer $t$,
$
\chi_G(t)=\chi\bigl((\mathbb{CP}^{t-1})_G\bigr).
$

Baranovsky and Sazdanovi\'c \cite{baranovsky2012graph} relate the algebraic and geometric constructions more precisely. If $D_G=\bigcup_{e\in E(G)} D_e\subseteq M^n$ and $A=H^*(M;R)$, their construction gives a spectral sequence whose $E_1$-page is the chromatic cochain complex $C_A^*(G)$ and which converges to the relative cohomology $H^*(M^n,D_G;R)$. For closed orientable $M$, Lefschetz duality identifies this relative cohomology, up to the usual degree reversal, with the homology of $M_G$. This is the form of the graph result that will be generalized later.

\subsection{Simplicial Chromatic Polynomial}

Cooper--de Silva--Sazdanovi\'c \cite{CDS2019} generalized graph configuration spaces to simplicial complexes. If $G$ is a graph, the graph configuration space $M_G$ agrees with the simplicial configuration space associated to the independence complex of $G$. Their construction leads, after taking Euler characteristic with compact supports, to the simplicial chromatic polynomial.

Let $S$ be a simplicial complex on vertex set $V=\{v_1,\ldots,v_n\}$, and let $M$ be an $m$-dimensional manifold. For any subset
$
\sigma=\{v_{i_0},\ldots,v_{i_k}\}\subseteq V
$
of cardinality $k+1$, define the corresponding diagonal
$
D_\sigma
=
\{(x_1,\ldots,x_n)\in M^n:x_{i_0}=\cdots=x_{i_k}\}.
$
When $\sigma$ is a $k$-simplex, $D_\sigma$ has codimension $mk$ in $M^n$.

\begin{defi}[\cite{CDS2019}]
Let $S$ be a simplicial complex on vertex set $V$, and let $\Delta^V$ be the simplex on $V$. The \textbf{simplicial configuration space} is
$
M_S=M^n\setminus\bigcup_{\sigma\in\Delta^V\setminus S}D_\sigma.
$
\end{defi}

Thus diagonals are deleted for all nonfaces of $S$. If $G$ is a graph and $\Delta(G)$ is its independence complex, then
$
M_{\Delta(G)}=M_G.
$

In the simplicial setting one needs analogues of deletion and contraction.

\begin{defi}[\cite{CDS2019}]
Let $S$ be a simplicial complex and let $\sigma\in S$ be a face. The \textbf{deletion} of $\sigma$ is
$
S\setminus\sigma=S\setminus \{\tau \in S |\sigma \subseteq \tau \},
$
the complex obtained by removing $\sigma$ and every simplex that contains $\sigma$.
\end{defi}

\begin{defi}
Let $S$ be a simplicial complex on $V$, and let
$\varnothing\ne\sigma\in S$. Let
\[
q_\sigma:V\longrightarrow W=(V\setminus\sigma)\sqcup\{v_\sigma\}
\]
identify all vertices of $\sigma$ to $v_\sigma$.
Define 
$S/\sigma =
\{\tau\subseteq W:q_\sigma^{-1}(\tau)\in S\}.$

\end{defi}

\begin{defi}[\cite{CDS2019}]
If $\sigma$ is a minimal nonface of $S$, the \textbf{addition} of $\sigma$ is the simplicial complex $S\cup\{\sigma\}$.
\end{defi}

Let $M$ be a smooth $m$-dimensional manifold without boundary,
and let $\sigma\in S$ be a $k$-simplex with $k\ge1$.
The coordinate identification along $\sigma$ gives 
$D_\sigma\cap M_S\cong M_{S/\sigma},
 $ and $
M_{S\setminus\sigma}=M_S\setminus D_\sigma.$

Thus the closed--open sequence gives, with coefficients in
a commutative ring $R$,
$$
\cdots\longrightarrow
H_c^i(M_{S\setminus\sigma};R)
\longrightarrow H_c^i(M_S;R)
\longrightarrow H_c^i(M_{S/\sigma};R)
\longrightarrow H_c^{i+1}(M_{S\setminus\sigma};R)
\longrightarrow\cdots.$$

If $M$ is $R$-oriented, the normal bundle of
$D_\sigma\cap M_S$ in $M_S$ is $R$-oriented and has
rank $mk$. The Thom sequence therefore also gives

$$\cdots\longrightarrow
H_i(M_{S\setminus\sigma};R)
\longrightarrow H_i(M_S;R)
\longrightarrow H_{i-mk}(M_{S/\sigma};R)
\longrightarrow H_{i-1}(M_{S\setminus\sigma};R)
\longrightarrow\cdots.$$

Whenever the rational compactly supported cohomology has
finite total dimension, define 
$\chi_c(S,M)
=
\sum_i(-1)^i\dim_{\mathbb Q}H_c^i(M_S;\mathbb Q).$

If $\sigma$ is a minimal nonface of $S$, put
$S^+=S\cup\{\sigma\}$.
Since $\sigma\in S^+$ and $S^+\setminus\sigma=S$,
the compactly supported cohomology sequence applied to
$S^+$ gives
$0=
\chi_c(S,M)-\chi_c(S^+,M)+\chi_c(S^+/\sigma,M),$
provided these Euler characteristics are defined.

\begin{defi}[\cite{CDS2019}]
The \textbf{simplicial chromatic polynomial} $\chi_c(S,t)$ is the polynomial determined, for positive integers $t$, by
$
\chi_c(S,t)
=
\chi_c\bigl(S,\mathbb{CP}^{t-1}\bigr).
$
Since $\mathbb{CP}^{t-1}$ has Euler characteristic $t$, this is the normalization used in \cite{CDS2019}.
\end{defi}

For $M=\mathbb{CP}^{t-1}$, the real dimension of $M_S$ is even. Under the usual finite-type hypotheses, Poincar\'e duality therefore gives equality of the ordinary and compactly supported Euler characteristics, so in this special case one may equivalently write
$
\chi_c(S,t)=\chi(M_S).
$

The simplicial chromatic polynomial recovers the ordinary chromatic polynomial of a graph.

\begin{prop}[Corollary 6.5 of \cite{CDS2019}]\label{CdSS65}
Let $G$ be a graph and let $\Delta(G)$ be its independence complex. Then
$\chi_c(\Delta(G),t)=\chi_G(t).$
\end{prop}

\subsection{Simplicial state-sum cohomology}
\label{subsec:simplicial-state-sum}

 We introduce the state-sum categorification of the simplicial chromatic polynomial for simplicial complexes, attributed to Cooper and Sazdanovi\'c, see also Section 8.3 in 
\cite{CDS2019}, before formulating it for hypergraphs.

Let $S$ be a finite simplicial complex with vertex set $V$, and write
$$
\mathrm{NF}(S)=\{\sigma\subseteq V:\sigma\notin S\}.
$$
A \emph{state} is a subset $T\subseteq\mathrm{NF}(S)$.
Let $\pi_0(T)$ be the set of equivalence classes of the relation on $V$
generated by declaring all vertices of each $\sigma\in T$ equivalent, and
put $k(T)=|\pi_0(T)|$. Vertices not contained in any member of $T$ form
singleton classes; in particular, $k(\varnothing)=|V|$.

This gives the numerical state sum
\begin{equation}\label{eq:simplicial-full-state-sum}
\chi_c(S,t)=
\sum_{T\subseteq\mathrm{NF}(S)}(-1)^{|T|}t^{k(T)}.
\end{equation}
Indeed, for $M=\mathbb{C}P^{t-1}$ the intersection
$D_T=\bigcap_{\sigma\in T}D_\sigma$ is naturally homeomorphic to
$M^{k(T)}$, with $D_\varnothing=M^V$.
Inclusion--exclusion for compactly supported Euler characteristic gives
the formula for every positive integer $t$, hence as a polynomial identity.

Let $A=\bigoplus_{j\geq 0}A_j$ be an associative, strictly commutative
$\mathbb{Z}$-algebra with degree-preserving multiplication, such that each
$A_j$ is a free abelian group of finite rank. Here commutativity means
$ab=ba$, with no signs arising from the internal grading.
The state $T$ contributes one tensor factor of $A$ for each component:
\begin{equation}\label{eq:simplicial-state-groups}
C_A^{i,j}(S)=
\bigoplus_{\substack{T\subseteq\mathrm{NF}(S)\\ |T|=i}}
\bigl(A^{\otimes k(T)}\bigr)_j.
\end{equation}
Tensor factors may be ordered by the least vertex of each component,
after choosing an order on $V$.

Fix an order on $\mathrm{NF}(S)$. For $\sigma\notin T$, adjoining $\sigma$
merges precisely the components met by its vertices. The corresponding
map $d_{T,\sigma}$ multiplies the factors of those components and is the
identity on all remaining factors. If $\sigma$ meets only one component,
$d_{T,\sigma}$ is the identity. Set
$$
n_T(\sigma)=\#\{\tau\in T:\tau<\sigma\},
\qquad
\left.d\right|_T=
\sum_{\sigma\in\mathrm{NF}(S)\setminus T}
(-1)^{n_T(\sigma)}d_{T,\sigma}.
$$
The unsigned maps commute around each square, so the cube signs give
$d^2=0$. The resulting cohomology is denoted $H_A^{i,j}(S)$ and is
independent, up to isomorphism, of the chosen ordering of the nonfaces.
The general hypergraph verification is given in Section~3.1.

Writing $\operatorname{qdim}A=\sum_{j\geq 0}q^j\operatorname{rank}_{\mathbb{Z}}A_j$,
Equation~\eqref{eq:simplicial-full-state-sum} gives
$$
\sum_{i,j}(-1)^i q^j\operatorname{rank}_{\mathbb{Z}}H_A^{i,j}(S)
=
\sum_{T\subseteq\mathrm{NF}(S)}
(-1)^{|T|}(\operatorname{qdim}A)^{k(T)}
=
\chi_c(S,\operatorname{qdim}A).
$$
These are identities of formal power series in general, and of
polynomials when $A$ has only finitely many nonzero graded pieces.
For $A=\mathbb{Z}[x]/(x^m)$ with $\deg x=1$, a basis consists of states
whose components are labeled by $1,x,\ldots,x^{m-1}$.
The graded-commutative version with Koszul signs will be treated separately
in Remark~3.5 for the comparison with configuration spaces.

\section{Chromatic Hypergraph Cohomology}\label{sec:ChromHyper}

\subsection{State-sum construction}
\label{subsec:hypergraph-state-sum}

The simplicial construction recalled in
Section~\ref{subsec:simplicial-state-sum} uses the nonfaces only as a finite
family of subsets of the vertex set: a state selects some of these subsets,
and adjoining another subset merges the components that it meets.
The same rule therefore defines a state-sum complex for an arbitrary
hypergraph. This formulation recovers the chromatic graph complex of
Helme--Guizon and Rong \cite{HGR2005, HGRArb2005} when every hyperedge has
cardinality two, and the full simplicial state-sum complex when the
hyperedges are all nonfaces of a simplicial complex.
We use it to establish the hypergraph deletion--contraction sequence and,
in Section~5, to compare the full simplicial complex with its
minimal-nonface reduction.

Throughout this subsection, $A=\bigoplus_{j\geq 0}A_j$ is an associative,
strictly commutative $\mathbb{Z}$-algebra with degree-preserving
multiplication and each $A_j$ free of finite rank, as in
Section~\ref{subsec:simplicial-state-sum}. No identity element is needed.
Our basic examples are $A_m=\mathbb{Z}[x]/(x^m)$ with $\deg x=1$.
For deletion--contraction we retain the edge-label convention of Section \ref{sec:background}.

\begin{defi}
Let $\mathcal G=(V,E)$ be a hypergraph. A \textbf{state} of $\mathcal G$ is a subset
$s\subseteq E$.  Write $[\mathcal G:s]$ for the corresponding spanning
subhypergraph and $k(s)$ for its number of connected components.
\end{defi}

To a state $s$ associate the graded abelian group
$C_{\mathcal A}(\mathcal G,s)=\mathcal A^{\otimes k(s)}.$ 
Equivalently, one assigns a homogeneous element of $\mathcal A$ to each
connected component of $[\mathcal G:s]$.  When $\mathcal A=A_2=
\mathbb Z[x]/(x^2)$ and one restricts to the basis $\{1,x\}$, this is exactly
the enhanced-state description recalled in Section~2.  If
$a_1\otimes\cdots\otimes a_{k(s)}$ is homogeneous, its internal degree is

$$\deg(a_1\otimes\cdots\otimes a_{k(s)})
=\sum_{r=1}^{k(s)}\deg a_r.$$

Define  
$C_{\mathcal A}^{i,j}(\mathcal G)
=
\bigoplus_{\substack{s\subseteq E\\ |s|=i}}
C_{\mathcal A}^{j}(\mathcal G,s),$
 and  
$C_{\mathcal A}^{i}(\mathcal G)
=
\bigoplus_j C_{\mathcal A}^{i,j}(\mathcal G).$

Here $C_{\mathcal A}^{j}(\mathcal G,s)$ denotes the homogeneous degree-$j$
part of $C_{\mathcal A}(\mathcal G,s)$.  Tensor factors may be ordered, for
example, by the least vertex in each component; commutativity of
$\mathcal A$ makes the resulting construction independent of this auxiliary
choice.

As an illustration, consider the hypergraph
$G$ on $V=\{1,2,3,4\}$ with hyperedges
$
E(G)=\big\{
\{1,2,3\},\{1,2,4\},\{2,3,4\}
\big\}.
$
Every nonempty subset of hyperedges spans a
connected component containing at least three
vertices, and any two distinct hyperedges
together connect all four vertices. Thus
$C_A^0(G)=A^{\otimes 4},$ $
C_A^1(G)=(A^{\otimes 2})^{\oplus 3},$   
$ C_A^2(G)=A^{\oplus 3}, $ and $ C_A^3(G)=A.$
The corresponding cube of states is shown in
Figure~\ref{fig:hgchaingpex}.

\newcommand{\StateCell}[4]{%
\begin{scope}[shift={#2}]
    \node[vertex,label={[vlab]right:$1$}] (#1v1) at (0,0) {};
    \node[vertex,label={[vlab]right:$2$}] (#1v2) at (0.8,0) {};
    \node[vertex,label={[vlab]left:$3$}] (#1v3) at (2,0) {};
    \node[vertex,label={[vlab]above:$4$}] (#1v4) at (1,-1) {};

    \pgfmathtruncatemacro{\EdgeA}{mod(#3,2)}
    \pgfmathtruncatemacro{\EdgeB}{mod(floor(#3/2),2)}
    \pgfmathtruncatemacro{\EdgeC}{mod(floor(#3/4),2)}

    \ifnum\EdgeA=1
        \node[hedgeA,fit=(#1v1)(#1v2)(#1v3)] {};
    \fi
    \ifnum\EdgeB=1
        \node[hedgeB,fit=(#1v1)(#1v2)(#1v4)] {};
    \fi
    \ifnum\EdgeC=1
        \node[hedgeC,fit=(#1v2)(#1v3)(#1v4)] {};
    \fi

    \node[below=8mm of #1v4] (#1alg) {$#4$};
    \node[statebox,fit=(#1v1)(#1v2)(#1v3)(#1v4)(#1alg)] (#1box) {};
\end{scope}
}

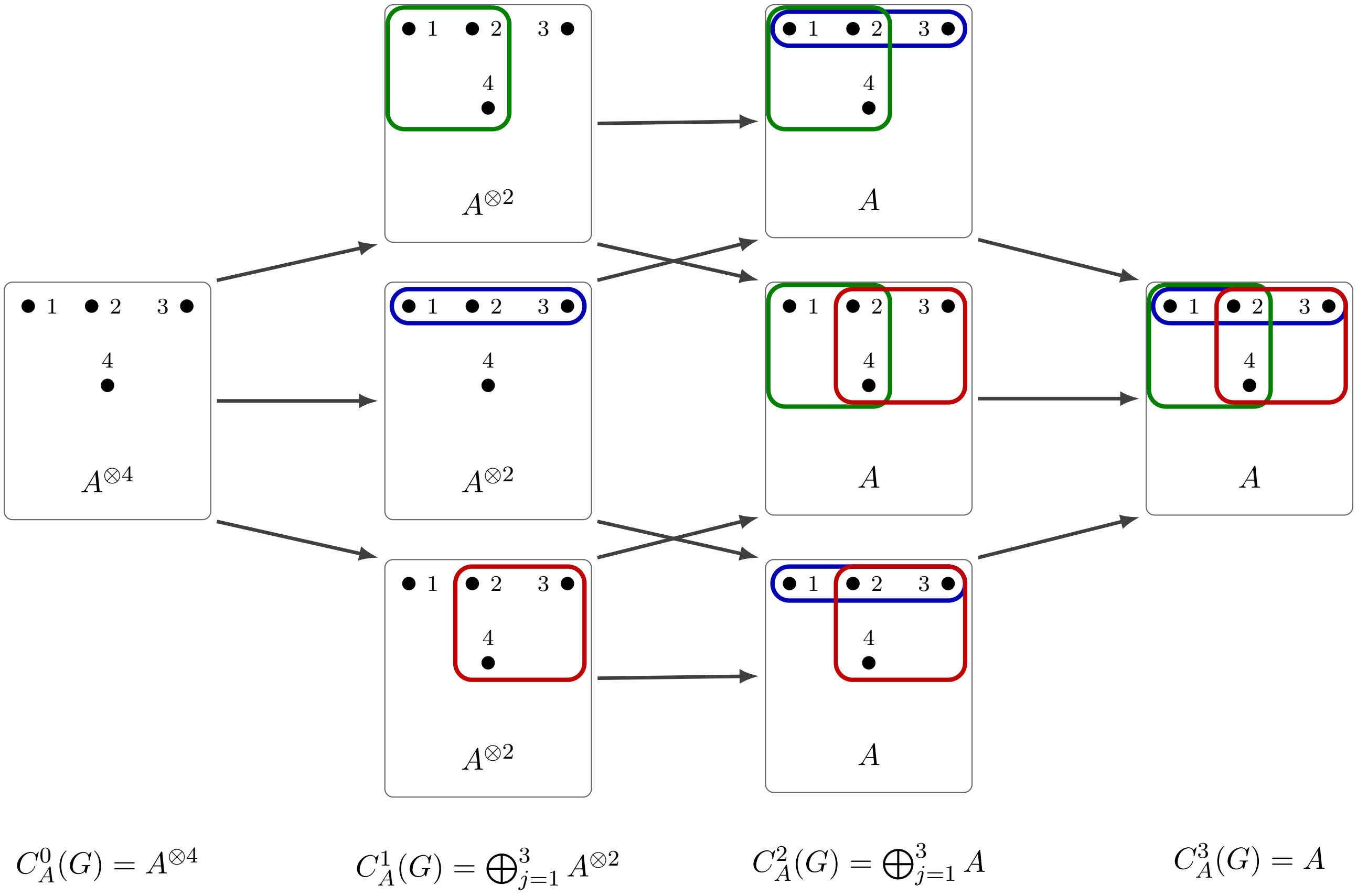
\begin{figure}[htbp]
\centering
\begin{tikzpicture}[
    >={Latex[length=2.5mm]},
    vertex/.style={fill=black,circle,inner sep=1.7pt},
    vlab/.style={font=\scriptsize},
    hedgeA/.style={draw=blue!70!black,line width=0.55mm,rounded corners=6pt,inner sep=3.5pt},
    hedgeB/.style={draw=green!50!black,line width=0.55mm,rounded corners=6pt,inner sep=5pt},
    hedgeC/.style={draw=red!75!black,line width=0.55mm,rounded corners=6pt,inner sep=3.5pt},
    statebox/.style={draw=black!60,rounded corners=3pt,inner sep=6pt},
    arr/.style={->,line width=0.45mm,draw=black!75,shorten >=2pt,shorten <=2pt}
]

\StateCell{S0}{(0,0)}{0}{A^{\otimes 4}}

\StateCell{S124}{(4.8,3.5)}{2}{A^{\otimes 2}}
\StateCell{S123}{(4.8,0)}{1}{A^{\otimes 2}}
\StateCell{S234}{(4.8,-3.5)}{4}{A^{\otimes 2}}

\StateCell{S123124}{(9.6,3.5)}{3}{A}
\StateCell{S124234}{(9.6,0)}{6}{A}
\StateCell{S123234}{(9.6,-3.5)}{5}{A}

\StateCell{Sall}{(14.4,0)}{7}{A}


\draw[arr] (S0box.north east) -- (S124box.south west);
\draw[arr] (S0box.east)       -- (S123box.west);
\draw[arr] (S0box.south east) -- (S234box.north west);

\draw[arr] (S124box.east)      -- (S123124box.west);
\draw[arr] (S124box.south east)-- (S124234box.north west);

\draw[arr] (S123box.north east)-- (S123124box.south west);
\draw[arr] (S123box.south east)-- (S123234box.north west);

\draw[arr] (S234box.north east)-- (S124234box.south west);
\draw[arr] (S234box.east)      -- (S123234box.west);

\draw[arr] (S123124box.south east) -- (Sallbox.north west);
\draw[arr] (S124234box.east)       -- (Sallbox.west);
\draw[arr] (S123234box.north east) -- (Sallbox.south west);


\node[below=40mm of S0box] {$C_A^0(G)=A^{\otimes 4}$};
\node[below=40mm of S123box] {$C_A^1(G)=\bigoplus_{j=1}^3 A^{\otimes 2}$};
\node[below=40mm of S124234box] {$C_A^2(G)=\bigoplus_{j=1}^3 A$};
\node[below=40mm of Sallbox] {$C_A^3(G)=A$};

\end{tikzpicture}

\caption{The cube of states for $G=([4],\{\{1,2,3\},\{1,2,4\},\{2,3,4\}\})$ where 
each state $s\subseteq E(G)$ contributes the summand
$A^{\otimes k(s)}$ to the cochain group $C_A^{|s|}(G)$.}
\label{fig:hgchaingpex}
\end{figure}

Fix a total ordering of the hyperedges of $\mathcal G$.  For
$F\in E\setminus s$, let  $n_s(F)=\#\{e\in s:e<F\}.$

We first define the per-edge map 
$d_{s,F}\colon C_{\mathcal A}(\mathcal G,s)
\longrightarrow C_{\mathcal A}(\mathcal G,s\cup\{F\}).$

Suppose that $F$ meets precisely $r$ connected components
$K_1,\ldots,K_r$ of $[\mathcal G:s]$.
If $r=1$, adding $F$ does not change the component partition and
$d_{s,F}$ is the identity under the natural identification of tensor
factors.  If $r\geq 2$, the components $K_1,\ldots,K_r$ merge into one
component; on the corresponding tensor factors $d_{s,F}$ is the iterated
multiplication
$\mu_r\colon \mathcal A^{\otimes r}\longrightarrow \mathcal A,$ 
$\mu_r(a_1\otimes\cdots\otimes a_r)=a_1\cdots a_r,$ and it is the identity on all remaining tensor factors.  Since
multiplication preserves degree, so does $d_{s,F}$.

The differential is
$d^i=
\sum_{\substack{s\subseteq E\\ |s|=i}}
\ \sum_{F\in E\setminus s}
(-1)^{n_s(F)}d_{s,F}
\colon
C_{\mathcal A}^{i,j}(\mathcal G)
\longrightarrow
C_{\mathcal A}^{i+1,j}(\mathcal G).$

For $\mathcal A=A_2$, this agrees with the labeled-state differential in
which the labels of all components met by $F$ are multiplied together.

\begin{prop}\label{prop:hyp-d-square-zero}
 The map $d$ satisfies $d^2=0$.
\end{prop}

\begin{proof}
Fix a state $s$ and distinct hyperedges $F,F'\notin s$.  The two unsigned
compositions from the summand indexed by $s$ to the summand indexed by
$s\cup\{F,F'\}$ agree:
$$d_{s\cup\{F\},F'}\circ d_{s,F}
=d_{s\cup\{F'\},F}\circ d_{s,F'}.$$
Indeed, both maps identify exactly the same collection of tensor factors
and multiply the factors lying in each component of
$[\mathcal G:s\cup\{F,F'\}]$.  This follows from associativity and
commutativity of multiplication in $\mathcal A$.  The cube signs are
opposite: if $F<F'$, then
$$n_s(F)+n_{s\cup\{F\}}(F')
\equiv
n_s(F')+n_{s\cup\{F'\}}(F)+1
\pmod 2.$$

Thus the two contributions cancel on every two-dimensional face of the
cube, and $d^2=0$.
\end{proof}

The resulting bigraded cohomology over algebra $\mathcal A$ is denoted by
$H_{\mathcal A}^{i,j}(\mathcal G)
=
H^i\bigl(C_{\mathcal A}^{*,j}(\mathcal G),d\bigr),$
 and 
$H_{\mathcal A}^{i}(\mathcal G)=\bigoplus_jH_{\mathcal A}^{i,j}(\mathcal G).$ 
For $\mathcal A=A_2$ we write $H^{i,j}(\mathcal G)$ when no
confusion can arise.

\begin{prop}\label{prop:hyp-euler-characteristic}
Let $\operatorname{qdim}(\mathcal A)
= \sum_{j\geq0}q^j\operatorname{rank}_{\mathbb Z}A_j.$ 
Then the graded Euler characteristic of the hypergraph cochain complex is 
$\sum_{i,j}(-1)^i q^j
\operatorname{rank}H_{\mathcal A}^{i,j}(\mathcal G)
=
\chi_{\mathcal G}\bigl(\operatorname{qdim}(\mathcal A)\bigr).$

In particular, for $A_2=\mathbb Z[x]/(x^2)$, 
$\sum_{i,j}(-1)^i q^j\operatorname{rank}H^{i,j}(\mathcal G)
=
\chi_{\mathcal G}(1+q).$
\end{prop}

\begin{proof}
For a state $s$, the graded dimension of
$C_{\mathcal A}(\mathcal G,s)=\mathcal A^{\otimes k(s)}$ is
$\operatorname{qdim}(\mathcal A)^{k(s)}$.  Hence
\[
\sum_i(-1)^i\operatorname{qdim}C_{\mathcal A}^{i}(\mathcal G)
=
\sum_{s\subseteq E}(-1)^{|s|}
\operatorname{qdim}(\mathcal A)^{k(s)}.
\]
The right-hand side is the hypergraph chromatic state sum from
Proposition~\ref{prop:hypergraph-state-sum}.  Euler characteristic is
unchanged upon passing to cohomology.
\end{proof}

\begin{thm}\label{thm:hyp-order-independent}
 The isomorphism type of $H_{\mathcal A}^{*,*}(\mathcal G)$ is independent
of the ordering of the hyperedges.
\end{thm}

\begin{proof}
 
This is the standard cube-sign argument used for chromatic graph
cohomology in \cite{HGR2005,HGRArb2005}.  It suffices to interchange two
adjacent hyperedges $e_r,e_{r+1}$.  Let $C$ and $C'$ denote the complexes
for the two orderings.  On the state summand indexed by $s\subseteq E$,
define
$
\Phi_s=(-1)^{\varepsilon(s)}\operatorname{id},
$ and $$\varepsilon(s)=
\begin{cases}
1,& e_r,e_{r+1}\in s,\\
0,&\text{otherwise}.
\end{cases}
$$

The per-edge maps themselves are independent of the edge ordering; only
the cube signs change.  A direct check on the two directions involving
$e_r,e_{r+1}$ gives $\Phi d=d'\Phi$, while all other directions are
unchanged.  Thus $\Phi\colon C\to C'$ is an isomorphism of bigraded
cochain complexes.  Adjacent transpositions generate the symmetric group,
so the result follows.
\end{proof}

For a simplicial complex $S$, let $H_S=(V,\mathrm{NF}(S))$ be its
hypergraph of all nonfaces. After using the same ordering of
$\mathrm{NF}(S)$ in both constructions, their state summands, per-edge
maps, and cube signs agree. Thus there is an isomorphism of bigraded
cochain complexes
$$
C_A^{*,*}(S)\cong C_A^{*,*}(H_S).
$$
Here $H_S$ uses \emph{all} nonfaces, whereas
$\mathcal{G}_S=(V,\mathrm{mnf}(S))$ uses only the minimal nonfaces.
The passage from $H_S$ to $\mathcal{G}_S$ is a reduction by cancellation,
not an equality of the full state cubes; it is discussed in Section~\ref{ssec:MNFStateSum}.

\begin{rmk}[Graded-commutative coefficients]
The construction of Section~3.1 uses a strictly commutative
coefficient algebra. For the comparison with configuration spaces
we also use a graded-commutative variant.
Let \(R\) be a commutative ring and let
\(A=\bigoplus_{j\ge0}A^j\) be an associative graded \(R\)-algebra
satisfying  $ab=(-1)^{|a||b|}ba$ for homogeneous \(a,b\). No unit is needed for the algebraic
construction below.

For a finite set $J$, let $A^{\otimes J}$ denote the tensor
product indexed by $J$, formed over $R$ using the Koszul
symmetry  $a\otimes b\longmapsto(-1)^{|a||b|}b\otimes a.$  Thus choosing an order on $J$ gives an ordinary ordered tensor product, and changing that order acts by the corresponding
graded permutation. For nonempty $J$, associativity and graded
commutativity define an iterated multiplication
\(\mu_J:A^{\otimes J}\to A\) independently of that choice.
A surjection \(\pi:J\to J'\) consequently defines
$$ \mu_\pi:
 A^{\otimes J}
 \xrightarrow{\ \gamma_\pi\ }
 \bigotimes_{K\in J'}A^{\otimes\pi^{-1}(K)}
 \xrightarrow{\ \bigotimes_{K\in J'}\mu_{\pi^{-1}(K)}\ }
 A^{\otimes J'}.$$

Here \(\gamma_\pi\) is the canonical regrouping in graded
\(R\)-modules, including its Koszul signs, and
\(A^{\otimes\varnothing}=R\).
These maps are functorial:
$\mu_{\pi'}\mu_\pi=\mu_{\pi'\pi}.$ Write $\pi_0(T)$ for the set of components of the spanning
subhypergraph \([G:T]\). Define
$$ C_{A,\mathrm{Kos}}^{p,q}(G)
 =
 \bigoplus_{\substack{T\subseteq E\\|T|=p}}
       \bigl(A^{\otimes\pi_0(T)}\bigr)^q.$$
For $e\notin T$, let
$\pi_{T,e}:\pi_0(T)\to\pi_0(T\cup\{e\})$ send a component
to the component containing it. With a fixed order on $E$, let $n_T(e)=\#\{f\in T:f<e\},$ and  $d_{\mathrm{chr}}\big|_T
 =
 \sum_{e\notin T}(-1)^{n_T(e)}\mu_{\pi_{T,e}}.$

Functoriality makes the unsigned cube squares commute, so the
cube signs imply \(d_{\mathrm{chr}}^2=0\). Set
$$ H_{A,\mathrm{Kos}}^{p,q}(G)
 =
 H^p\bigl(C_{A,\mathrm{Kos}}^{*,q}(G),d_{\mathrm{chr}}\bigr).$$
The edge-ordering argument and the state decomposition for
deletion--contraction apply to this signed complex as well.
No finiteness or projectivity assumption is needed for these
algebraic statements.

If $A$ is concentrated in even degrees, or if $2=0 $ in $R$,
the Koszul signs are trivial and this is the strictly
commutative state-sum complex with coefficients in $R$.
We retain the subscript $\mathrm{Kos}$ to distinguish this
variant from the original grading convention in Section~3.1.
\end{rmk}

\subsection{Deletion--contraction}

The deletion--contraction sequence is the hypergraph analogue of the
Helme--Guizon--Rong exact sequence \cite[Theorem~3.1]{HGRArb2005}.  The
edge-labeled contraction convention from Section~2 is essential here:
a contraction may cause two distinct hyperedges to acquire the same
incident vertex set, but their edge labels are retained.  Consequently 
$E(\mathcal G/F)=E(\mathcal G)\setminus\{F\}$ 
as labeled sets.

\begin{prop}\label{prop:ses}
Let $F$ be a hyperedge of $\mathcal G$.  There is a short exact sequence
of bigraded cochain complexes 
$\begin{tikzcd}
0 \arrow{r}
& C_{\mathcal A}^{i-1,j}(\mathcal G/F)
  \arrow{r}{\alpha}
& C_{\mathcal A}^{i,j}(\mathcal G)
  \arrow{r}{\beta}
& C_{\mathcal A}^{i,j}(\mathcal G-F)
  \arrow{r}
& 0.
\end{tikzcd}$

\end{prop}

\begin{proof}
 
By Theorem~\ref{thm:hyp-order-independent}, the hyperedges may be ordered
so that $F$ is last.  Let $C_F^i(\mathcal G)\subseteq
C_{\mathcal A}^i(\mathcal G)$ be the direct sum of all state summands
indexed by states containing $F$.  Because the differential only adds
hyperedges, $C_F^*(\mathcal G)$ is a subcomplex.

For every state $s\subseteq E(\mathcal G)\setminus\{F\}$, contraction
induces a natural bijection between the connected components of
$[\mathcal G/F:s]$ and those of $[\mathcal G:s\cup\{F\}]$.  Hence there is
a canonical graded isomorphism
\[
C_{\mathcal A}(\mathcal G/F,s)
\cong
C_{\mathcal A}(\mathcal G,s\cup\{F\}).
\]
These isomorphisms assemble to 
$\alpha\colon C_{\mathcal A}^{i-1,j}(\mathcal G/F)
\xrightarrow{\ \cong\ } C_F^{i,j}(\mathcal G).$

Since $F$ is last, the cube signs for adding any other edge are the same on
both sides, and the per-edge multiplication maps agree under the component
correspondence.  Thus $\alpha$ is an isomorphism of cochain complexes onto
$C_F^*(\mathcal G)$.

The quotient by this subcomplex is obtained by retaining only states that
do not contain $F$; these are precisely the states of $\mathcal G-F$.
The projection therefore gives 
$\beta\colon C_{\mathcal A}^{i,j}(\mathcal G)
\twoheadrightarrow C_{\mathcal A}^{i,j}(\mathcal G-F),$ 
with kernel $C_F^{i,j}(\mathcal G)=\operatorname{im}\alpha$.  This proves
exactness.

\end{proof}

If parallel hyperedges created by contraction were collapsed at the
chain level, the state-by-state identification above could fail.  This is
why the labelled contraction convention is used for the cohomological
construction.  Parallel hyperedges may be forgotten after decategorifying,
since they impose the same coloring condition.

\begin{thm}\label{thm:les}
 
For every internal degree $j$, Proposition~\ref{prop:ses} induces a long
exact sequence
\[
\begin{tikzcd}[column sep=small]
\cdots \arrow{r}
& H_{\mathcal A}^{i-1,j}(\mathcal G/F)
  \arrow{r}{\alpha^*}
& H_{\mathcal A}^{i,j}(\mathcal G)
  \arrow{r}{\beta^*}
& H_{\mathcal A}^{i,j}(\mathcal G-F)
  \arrow{r}{\gamma^*}
& H_{\mathcal A}^{i,j}(\mathcal G/F)
  \arrow{r}{\alpha^*}
& H_{\mathcal A}^{i+1,j}(\mathcal G)
  \arrow{r}
& \cdots .
\end{tikzcd}
\]
Taking the direct sum over $j$ gives the corresponding long exact sequence
for $H_{\mathcal A}^{i}(\mathcal G)$.

\end{thm}

The alternating sum of graded ranks in this long exact sequence recovers
\[
\chi_{\mathcal G}(t)=
\chi_{\mathcal G-F}(t)-\chi_{\mathcal G/F}(t),
\]
so the sequence categorifies hypergraph deletion--contraction in exactly
the same sense as the graph sequence of Helme--Guizon and Rong
\cite{HGR2005,HGRArb2005}.

\subsection{Coefficient algebras and computations}\label{subsec:coefficient-algebras}

Helme--Guizon and Rong's arbitrary-algebra construction
\cite{HGRArb2005} shows that graph chromatic cohomology is
not restricted to $A_2$. Lowrance and Sazdanovi\'c proved
that the integral $A_2$ chromatic homology of a graph
is determined by its chromatic polynomial \cite{lowrance2017chromatic}.
This phenomenon is special to $A_2$:
Pabiniak--Przytycki--Sazdanovi\'c constructed
cochromatic graphs distinguished by
$A_3=\mathbb{Z}[x]/(x^3)$ chromatic cohomology
\cite{pabiniak2009first}, and further examples were found
by Sazdanovi\'c and Scofield \cite{sazdanovic2018patterns}.
The same coefficient-algebra flexibility is
available for hypergraph complexes.

The integral $A_2$-rigidity theorem for graphs does not extend
to hypergraphs: Proposition~\ref{prop:integral-a2-counterexample}
exhibits two hypergraphs with equal chromatic polynomials but
different integral cohomology in bidegree $(1,3).$


We consider examples with one hyperedge.
For $k\ge2$ let
$A_k=\mathbb Z[x]/(x^k),$ $\deg x=1,$ and let $\theta_n$ be the hypergraph on $n$ vertices with a single
$n$-vertex hyperedge.

\begin{prop}\label{prop:theta-ak}
For $0\le d\le n(k-1)$ define 
$N_{n,k}(d)
=
[q^d](1+q+\cdots+q^{k-1})^n.$

Then $H_{A_k}^{i,d}(\theta_n)=0$ for $i>0$, and
\[
H_{A_k}^{0,d}(\theta_n)
\cong
\begin{cases}
0, & d=0,\\[2mm]
\mathbb Z^{\,N_{n,k}(d)-1}, & 1\le d\le k-1,\\[2mm]
\mathbb Z^{\,N_{n,k}(d)}, & k\le d\le n(k-1),\\[2mm]
0, & \text{otherwise}.
\end{cases}
\]
Equivalently, 
$H_{A_k}^{0}(\theta_n)
\cong
\bigoplus_{d=1}^{k-1}
\mathbb Z^{\,N_{n,k}(d)-1}\{d\}
\oplus
\bigoplus_{d=k}^{n(k-1)}
\mathbb Z^{\,N_{n,k}(d)}\{d\}.$

\end{prop}

\begin{proof}
There are only two cochain groups: 
$C_{A_k}^{0}(\theta_n)=A_k^{\otimes n}$, and 
$C_{A_k}^{1}(\theta_n)=A_k.$ 
The differential is the $n$-fold multiplication 
$\mu_n\colon A_k^{\otimes n}\longrightarrow A_k,$ 
 sending 
$x^{a_1}\otimes\cdots\otimes x^{a_n}
\longmapsto x^{a_1+\cdots+a_n},$ 
where the image is $0$ if $a_1+\cdots+a_n\ge k$.  The map is surjective:
$x^d$ for $0\le d<k$ is the image of
$x^d\otimes1\otimes\cdots\otimes1$.  Hence $H^1=0$.

The degree-$d$ part of $A_k^{\otimes n}$ has rank $N_{n,k}(d)$.  For
$0\le d<k$, the degree-$d$ part of the target has rank one and the
restriction of $\mu_n$ is surjective, so the kernel has rank
$N_{n,k}(d)-1$.  For $d\ge k$, the target has no degree-$d$ part, so the
entire degree-$d$ summand lies in the kernel.  This gives the stated
formula.
\end{proof}

\begin{cor}\label{cor:theta-a2}
 
For $A_2=\mathbb Z[x]/(x^2)$ one has
$N_{n,2}(d)=\binom nd$, and therefore
\[
H_{A_2}^{i}(\theta_n)
\cong
\begin{cases}
\displaystyle
\mathbb Z^{n-1}\{1\}
\oplus
\bigoplus_{d=2}^{n}\mathbb Z^{\binom nd}\{d\},
& i=0,\\[4mm]
0,&i>0.
\end{cases}
\]
\end{cor}

For $k>2$, the multiplicity in internal degree $d$ is generally not
$\binom nd$.  It is the number $N_{n,k}(d)$ of bounded weak compositions
$a_1+\cdots+a_n=d$ with $0\le a_r<k$.  In particular, for $d<k$, 
$N_{n,k}(d)=\binom{n+d-1}{d},$ 
which explains why the binomial-coefficient formula valid for $A_2$ does
not extend unchanged to $A_k$.

\section{Hypergraph Configuration Spaces}
\label{sec:hypergraph-configuration-spaces}

Eastwood and Huggett associated configuration spaces to graphs and used the
Leray sequence to obtain a geometric categorification of the graph chromatic
polynomial \cite{eastwood2007euler}. Cooper--de Silva--Sazdanovi\'{c}
extended this construction to simplicial complexes \cite{CDS2019}.  The same
geometric construction applies to hypergraphs: a hyperedge imposes the
condition that all coordinates indexed by its vertices are not simultaneously
equal.  The resulting spaces recover the graph configuration spaces of
Eastwood--Huggett and, after passage to independence complexes, the simplicial
configuration spaces of Cooper--de Silva--Sazdanovi\'{c}.

Let $M$ be an $m$-dimensional manifold and let
$\mathcal G=(V,E)$ be a finite hypergraph with
$V=\{v_1,\ldots,v_n\}$.  For a hyperedge
$e=\{v_{i_1},\ldots,v_{i_k}\}$ define the corresponding diagonal by
$
D_e
=
\bigl\{(x_1,\ldots,x_n)\in M^n:
 x_{i_1}=\cdots=x_{i_k}\bigr\}.
$

\begin{defi}
The \textbf{hypergraph configuration space} of $\mathcal G$ in $M$ is
$
M_{\mathcal G}
=
M^n\setminus\bigcup_{e\in E} D_e.
$
\end{defi}

If $e$ has cardinality $k$, then
$D_e\cong M^{n-k+1}$ and hence has codimension $m(k-1)$ in $M^n$.
If $M$ is orientable, then the normal bundle of $D_e$ is orientable;
indeed it is naturally isomorphic, up to pullback, to a direct sum of
$k-1$ copies of $TM$.

\begin{prop}\label{prop:independence-configuration-agreement}
Let $\mathcal G=(V,E)$ be a finite hypergraph with no singleton hyperedges, and let
$S=\Delta(\mathcal G)$ be its independence complex, which is then a simplicial complex
on the vertex set $V$. Then
$M_S=M_{\mathcal G}.$
In particular, the hypergraph configuration space depends only on the
inclusion-minimal hyperedges of $\mathcal G$.
\end{prop}

\begin{proof}
A subset $\sigma\subseteq V$ is a nonface of $S=\Delta(\mathcal G)$ if and
only if it contains a hyperedge $e\in E$.  Whenever $e\subseteq\sigma$,
we have $D_\sigma\subseteq D_e$.  Conversely, every hyperedge is a
nonface of $S$.  Therefore
$
\bigcup_{\sigma\notin S}D_\sigma
=
\bigcup_{e\in E} D_e,
$
and the complements agree.
\end{proof}

\subsection{Deletion--contraction}

The geometric deletion--contraction sequence is obtained from the standard
Leray--Thom exact sequence.  We use both its homological form and its
compactly supported cohomological form; the latter avoids the degree shift in
Euler-characteristic computations, as in \cite[Section~3]{CDS2019}.

\begin{lem}[Leray--Thom sequence; cf. \cite{leray1959calcul,CDS2019}]
\label{lem:leray-hypergraph}
Let $X$ be a  manifold and let $Y\subseteq X$ be a closed submanifold of
codimension $d$ with orientable normal bundle.  Then there are long exact
sequences
\begin{equation}
    \cdots\longrightarrow H_i(X\setminus Y)
\longrightarrow H_i(X)
\longrightarrow H_{i-d}(Y)
\longrightarrow H_{i-1}(X\setminus Y)
\longrightarrow\cdots
\end{equation}

 and 
 \begin{equation}
 \cdots\longrightarrow H_c^i(X\setminus Y)
\longrightarrow H_c^i(X)
\longrightarrow H_c^i(Y)
\longrightarrow H_c^{i+1}(X\setminus Y)
\longrightarrow\cdots.    
 \end{equation}

\end{lem}

Fix a hyperedge $f\in E$ of cardinality $k$, and set
$
X=M_{\mathcal G\setminus f}
=
M^n\setminus\bigcup_{e\in E\setminus\{f\}} D_e,
\qquad
Y=X\cap D_f.
$
Then $X\setminus Y=M_{\mathcal G}$.  The remaining identification is the
hypergraph analogue of the contraction lemma in
\cite{eastwood2007euler,CDS2019}.

\begin{lem}\label{lem:hypergraph-contraction-space}
With the edge-labelled contraction convention of Section~2, there is a
natural homeomorphism
$
Y\cong M_{\mathcal G/f}.
$
No clutter assumption is required.  Parallel hyperedges created by
contraction define repeated diagonals and therefore do not change the
configuration space.
\end{lem}

\begin{proof}
Let $\pi_f\colon V\to V/f$ be the quotient map that identifies all vertices
of $f$ with a single vertex $v_f$.  Restricting to $D_f$ identifies the
coordinates indexed by $f$, and hence gives a canonical homeomorphism
$
q_f\colon D_f\xrightarrow{\cong} M^{V/f}.
$
For every hyperedge $e\neq f$, let
$\overline e=\pi_f(e)$ be its image in the contracted hypergraph.  By
construction,
$
q_f\bigl(D_f\cap D_e\bigr)=D_{\overline e}.
$
Consequently,
\begin{align*}
q_f(Y)
&=q_f\left(
D_f\setminus\bigcup_{e\neq f}(D_f\cap D_e)
\right)\\
&=M^{V/f}\setminus\bigcup_{e\neq f}D_{\overline e}
=M_{\mathcal G/f}.
\end{align*}
The restriction of $q_f$ therefore gives the required homeomorphism.
\end{proof}

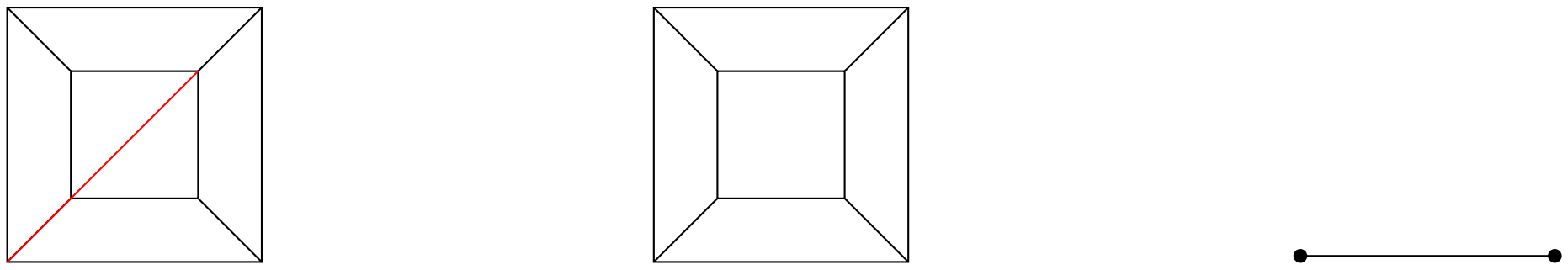
\begin{figure}[ht]
\begin{subfigure}{.30\textwidth}
  \centering
  \begin{tikzpicture}
  \draw (0, 0) -- (2, 0) -- (2, 2) -- (0, 2) -- cycle;
  \draw (.5, .5) -- (1.5, .5) -- (1.5, 1.5) -- (.5, 1.5) -- cycle;
  \draw (0, 0) -- (.5, .5);
  \draw (2, 0) -- (1.5, .5);
  \draw (2, 2) -- (1.5, 1.5);
  \draw (0, 2) -- (.5, 1.5);
  \draw[red] (0, 0) -- (1.5, 1.5);
  \end{tikzpicture}
  \caption{$M_\mathcal{G}$}
  \label{fig:mg}
\end{subfigure}
\begin{subfigure}{.30\textwidth}
  \centering
  \begin{tikzpicture}
  \draw (0, 0) -- (2, 0) -- (2, 2) -- (0, 2) -- cycle;
  \draw (.5, .5) -- (1.5, .5) -- (1.5, 1.5) -- (.5, 1.5) -- cycle;
  \draw (0, 0) -- (.5, .5);
  \draw (2,0) -- (1.5, .5);
  \draw (2, 2) -- (1.5, 1.5);
  \draw (0, 2) -- (.5, 1.5);
  \end{tikzpicture}
  \caption{$M_{\mathcal{G} \setminus e}$}
  \label{fig:mgdeletee}
\end{subfigure}
\begin{subfigure}{.30\textwidth}
  \centering
  \begin{tikzpicture}
  \node[fill=black, circle, scale = .3] (1) at (0,0) {};
  \node[fill= black, circle, scale = .3] (2) at (2, 0) {};
  \draw (0, 0) -- (2, 0);
  \end{tikzpicture}
  \caption{$M_{\mathcal{G}/e}$}
  \label{fig:mgcontracte}
\end{subfigure}

\caption{Hypergraph configuration spaces for $\mathcal{G}$, $\mathcal{G}\setminus e$ and $\mathcal{G} / e$ where $\mathcal{G}$ is the hypergraph on three vertices with hyperedge $123$ and $M = [0, 1]$.}
\label{fig:configspaceexample}
\end{figure}

The geometric identification in Lemma \ref{lem:hypergraph-contraction-space} can be
illustrated by a hypergraph with a single hyperedge.
Let $G$ have vertex set $\{1,2,3\}$ and hyperedge
$e=\{1,2,3\}$, and take $M=[0,1]$ (note that this particular $M$ has boundary, but we make this choice for illustrative purposes).
Then $M_{G-e}=[0,1]^3,$
while $ M_G=[0,1]^3\setminus
\{(x,x,x):x\in[0,1]\}.$
Thus $M_G$ is the unit cube with its main diagonal
removed. On the other hand, contracting $e$
identifies all three vertices, giving
$ M_{G/e}\cong[0,1].$
Under the identification of $D_e$ with
$M_{G/e}$, the intersection
$M_{G-e}\cap D_e$ is precisely the
diagonal removed from the cube.
These spaces are illustrated in
Figure~\ref{fig:configspaceexample}.

\begin{thm}\label{thm:hypergraph-configuration-les}
Let $\mathcal G=(V,E)$ be a finite hypergraph, let $M$ be an orientable
$m$-manifold, and let $f\in E$ have cardinality $k$.  Then there are long
exact sequences
\begin{equation}
    \cdots\longrightarrow H_i(M_{\mathcal G})
\longrightarrow H_i(M_{\mathcal G\setminus f})
\longrightarrow H_{i-m(k-1)}(M_{\mathcal G/f})
\longrightarrow H_{i-1}(M_{\mathcal G})
\longrightarrow\cdots
\end{equation} 
and
$
\cdots\longrightarrow H_c^i(M_{\mathcal G})
\longrightarrow H_c^i(M_{\mathcal G\setminus f})
\longrightarrow H_c^i(M_{\mathcal G/f})
\longrightarrow H_c^{i+1}(M_{\mathcal G})
\longrightarrow\cdots.
$
\end{thm}

\begin{proof}
Apply Lemma~\ref{lem:leray-hypergraph} to
$X=M_{\mathcal G\setminus f}$ and $Y=X\cap D_f$.
The submanifold $Y$ has codimension $m(k-1)$ in $X$, and its normal bundle
is orientable because $M$ is orientable.  The identifications
$X\setminus Y=M_{\mathcal G}$ and
$Y\cong M_{\mathcal G/f}$ from
Lemma~\ref{lem:hypergraph-contraction-space} give the stated sequences.
\end{proof}

For a locally compact space of finite cohomological type, write
$
\chi_{\mathrm{cpt}}(X)
=
\sum_i(-1)^i\operatorname{rank}H_c^i(X)
$
for the compactly supported Euler characteristic.

\begin{cor}\label{cor:hypergraph-config-deletion-contraction}
Under the hypotheses of Theorem ~\ref{thm:hypergraph-configuration-les},
assume in addition that
$M_{\mathcal G}$, $M_{\mathcal G\setminus f}$, and $M_{\mathcal G/f}$
have finite-dimensional compactly supported rational cohomology
in total. Then
$$
\chi_{\mathrm{cpt}}(M_{\mathcal G})
-\chi_{\mathrm{cpt}}(M_{\mathcal G\setminus f})
+\chi_{\mathrm{cpt}}(M_{\mathcal G/f})=0.
$$
\end{cor}

\begin{proof}
Take the alternating sum of ranks in the compactly supported cohomology
sequence of Theorem~\ref{thm:hypergraph-configuration-les}.
\end{proof}

The compactly supported formulation is preferable for arbitrary $m$.
If one instead takes Euler characteristics in the homology sequence, the
contraction term carries the factor $(-1)^{m(k-1)}$.  In particular, the
unshifted deletion--contraction sign is recovered whenever $m$ is even.

\subsection{Euler characteristic and the chromatic polynomial}

The configuration-space Euler characteristic admits a direct state-sum
calculation, which is the hypergraph analogue of the graph calculation of
Eastwood--Huggett and the simplicial calculation of
Cooper--de Silva--Sazdanovi\'{c} \cite{eastwood2007euler,CDS2019}.

\begin{prop}\label{prop:hypergraph-config-euler-general}
Assume that $M$ has finite compactly supported Euler characteristic.  Then
$
\chi_{\mathrm{cpt}}(M_{\mathcal G})
=
\chi_{\mathcal G}\bigl(\chi_{\mathrm{cpt}}(M)\bigr).
$
If $M$ is compact, this becomes
$
\chi_{\mathrm{cpt}}(M_{\mathcal G})
=
\chi_{\mathcal G}\bigl(\chi(M)\bigr).
$
\end{prop}

\begin{proof}
For $T\subseteq E$, set
$
D_T=\bigcap_{e\in T} D_e,
$ $ D_\varnothing=M^n.
$
The equalities imposed by the hyperedges of $T$ identify precisely the
coordinates lying in the same connected component of
$[\mathcal G:T]$.  Thus
$
D_T\cong M^{k(T)}.
$
Inclusion--exclusion for compactly supported Euler characteristic gives
\begin{align*}
\chi_{\mathrm{cpt}}(M_{\mathcal G})
&=
\sum_{T\subseteq E}(-1)^{|T|}
\chi_{\mathrm{cpt}}(D_T)\\
&=
\sum_{T\subseteq E}(-1)^{|T|}
\chi_{\mathrm{cpt}}(M)^{k(T)}.
\end{align*}
The final expression is the hypergraph chromatic state sum from
Proposition~\ref{prop:hypergraph-state-sum}.
\end{proof}

\begin{thm}\label{thm:hypergraph-config-chromatic}
Let $M=\mathbb{CP}^{t-1}$.  Then
$
\chi_{\mathcal G}(t)=\chi(M_{\mathcal G}).
$
\end{thm}

\begin{proof}
Since $\chi(\mathbb{CP}^{t-1})=t$, Proposition~\ref{prop:hypergraph-config-euler-general}
gives
$
\chi_{\mathrm{cpt}}(M_{\mathcal G})=\chi_{\mathcal G}(t).
$
The space $M_{\mathcal G}$ is an open submanifold of the complex manifold
$(\mathbb{CP}^{t-1})^n$ and therefore has even real dimension.  By
Poincar\'{e} duality with compact supports,
$\chi_{\mathrm{cpt}}(M_{\mathcal G})=\chi(M_{\mathcal G})$, which proves the
claim.
\end{proof}

\subsection{The Bendersky--Gitler spectral sequence}

The graph spectral sequence of Baranovsky--Sazdanovi\'c
\cite{baranovsky2012graph}, based on the construction of Bendersky and Gitler
\cite{bendersky1991cohomology}, extends to hypergraph diagonals.
A hyperedge may merge more than two components; the induced
cohomology map is then an iterated cup product.
We give a sheaf-theoretic proof that specifies the signs,
convergence, and duality.

All manifolds below are Hausdorff, second countable, and without
boundary; a closed manifold is additionally compact.
Let  $G=(V,E) $ be a finite hypergraph with  $n=|V| $.
For  $T\subseteq E $, write
 $$
 D_T=\bigcap_{e\in T} D_e,\qquad
 D_\varnothing=M^n,\qquad
 D_G=\bigcup_{e\in E} D_e,\qquad
 M_G=M^n\setminus D_G.
 $$

\begin{lem}[Local linear model]
For every  $x\in M^n $, there is an open neighbourhood  $W $
and a homeomorphism  $W\cong(\mathbb R^m)^n $ taking  $x $ to
the origin and taking each  $D_e\cap W $ either to the
empty set or to the linear subspace
 $$
 \{(z_1,\ldots,z_n):z_i=z_j\text{ for all }i,j\in e\}.
 $$
In particular,  $D_G $ is locally contractible.
\end{lem}

\begin{proof}
Let  $y_1,\ldots,y_s $ be the distinct values of the coordinates
of  $x $, and write  $x_i=y_{a(i)} $.
Choose pairwise disjoint chart neighbourhoods  $U_a $ of  $y_a $
and charts
 $\varphi_a:U_a\cong\mathbb R^m $ with  $\varphi_a(y_a)=0 $.
Use the product chart on  $W=\prod_i U_{a(i)} $.
If  $e $ contains indices  $i,j $ with  $a(i)\ne a(j) $, then
 $D_e\cap W=\varnothing $.
Otherwise its coordinates use the same chart, so the equality
conditions become precisely the stated linear equations.
At a point of  $D_G $, intersections with sufficiently small
balls are unions of linear subspaces through the origin and
contract to the origin by radial contraction.
\end{proof}

\begin{thm}\label{thm:BG-SS}
Let  $M $ be a closed topological manifold of dimension  $m $,
let  $R $ be a commutative ring, and assume that
 $A=H^*(M;R) $ is a finitely generated projective  $R $-module.
Let  $G=(V,E) $ be a finite hypergraph, and fix an order on  $E $.
There is a strongly convergent first-quadrant cohomological
spectral sequence
 $$
 E_1^{p,q}
 =
 \bigoplus_{\substack{T\subseteq E\\|T|=p}}H^q(D_T;R)
 \Longrightarrow H_c^{p+q}(M_G;R)
 $$
such that
 $ (E_1^{*,*},d_1)
 \cong
 (C_{A,\mathrm{Kos}}^{*,*}(G),d_{\mathrm{chr}}),
$ and $E_2^{p,q}\cong H_{A,\mathrm{Kos}}^{p,q}(G).$ 
Its differentials have bidegree  $(r,1-r) $: $d_r:E_r^{p,q}\rightarrow E_r^{p+r,q-r+1}.$ 
Moreover, $H_c^s(M_G;R)\cong H^s(M^n,D_G;R).$ 
If  $M $ is  $R $-oriented, then
 $H_c^s(M_G;R)\cong H_{mn-s}(M_G;R). $ 
Thus the abutment in total degree  $p+q $ identifies, in the
oriented case, with ordinary homology in degree  $mn-p-q $.
\end{thm}

\begin{proof}
Write  $X=M^n $,  $U=M_G $, and  $N=|E| $. Let
 $j:U\hookrightarrow X $ and  $i_T:D_T\hookrightarrow X $
be the inclusions. All sheaves are sheaves of  $R $-modules;
 $R_Z $ denotes the constant sheaf on  $Z $. For the open inclusion $j:U\hookrightarrow X$, $j_!R_U$ is the constant sheaf on $U$ extended by zero to $X$. Its stalk is $R$ at points of $U$ and zero at points of $X\setminus U$. On an open set $O\subseteq X$, its sections are locally constant $R$-valued functions on $O\cap U$ whose support is closed in $O$ and contained in $U$; equivalently, they vanish near every point of $O\setminus U$. It is not generally the same as $j_*R_U$.

\smallskip
\noindent\emph{The intersection resolution.}
For  $0\le p\le N $, set
 $
 \mathcal K^p
 =
\displaystyle \bigoplus_{\substack{T\subseteq E\\|T|=p}}(i_T)_*R_{D_T},
$ and $
 \mathcal K^0=R_X.
 $ 
Let
 $\rho_{T,e}:(i_T)_*R_{D_T}\to
(i_{T\cup\{e\}})_*R_{D_{T\cup\{e\}}} $
be the restriction morphism. Define
 $$
 \delta\big|_{(i_T)_*R_{D_T}}
 =
 \sum_{e\notin T}(-1)^{n_T(e)}\rho_{T,e}.
 $$
The restriction morphisms commute around each square, hence
 $\delta^2=0 $.

The augmented sequence $ 0\longrightarrow j_!R_U\longrightarrow\mathcal K^0
 \xrightarrow{\delta}\mathcal K^1
 \xrightarrow{\delta}\cdots
 \xrightarrow{\delta}\mathcal K^N\longrightarrow0 $ is exact. To see this, fix  $x\in X $ and put
 $E_x=\{e\in E:x\in D_e\} $. Since  $x\in D_T $ exactly
when  $T\subseteq E_x $,
 $$
 (\mathcal K^p)_x
 =
 \bigoplus_{\substack{T\subseteq E_x\\|T|=p}}R.
 $$
With the induced edge ordering and cube signs, the stalk
complex is the tensor product
 $$
 (\mathcal K^\bullet)_x
 \cong
 \bigotimes_{e\in E_x}
       \bigl(R\xrightarrow{\mathrm{id}}R\bigr),
 $$
where each factor occupies degrees  $0 $ and  $1 $.
If  $E_x=\varnothing $, then  $x\in U $ and the augmented
sequence is  $0\to R\xrightarrow{\mathrm{id}}R\to0 $.
If  $E_x\ne\varnothing $, then  $(j_!R_U)_x=0 $, and the
tensor product is contractible: each of its two-term factors
is contractible, and a contraction of one factor extends
to the total tensor product. Thus the sequence is exact
on every stalk.

Consequently  $j_!R_U\to\mathcal K^\bullet $ is a
quasi-isomorphism. Since  $X $ is compact,
 $$
 \mathbb H^s(X;\mathcal K^\bullet)
 \cong H^s(X;j_!R_U)
 \cong H_c^s(U;R).
 $$
Here compactly supported sheaf cohomology agrees with the
usual compactly supported cohomology on the manifold  $U $;
we use the standard sheaf-cohomology comparisons
\cite{bredon1997sheaf, iversen2012cohomology}.

\smallskip
\noindent\emph{The filtration and its signs.}
Apply the functorial Godement resolution to each
$\mathcal K^p$, and denote the resulting double complex
of flabby sheaves by $\mathcal I^{p,q}$. 
Functoriality lifts  $\delta $ to a horizontal differential
commuting with the resolution differential  $d_{\mathrm{res}} $.
On global sections, use
 $\operatorname{Tot}^s
 = \bigoplus_{p+q=s}\Gamma(X,\mathcal I^{p,q}),
 $ and $
 D\big|_{(p,q)}=\delta+(-1)^p d_{\mathrm{res}}.$
Then  $D^2=0 $, and this total complex computes
 $\mathbb H^*(X;\mathcal K^\bullet) $.
Its decreasing column filtration is
 $$
 F^a\operatorname{Tot}^s
 =
 \bigoplus_{\substack{p+q=s\\p\ge a}}
       \Gamma(X,\mathcal I^{p,q}).
 $$
It is finite, since  $F^0=\operatorname{Tot} $ and
 $F^{N+1}=0 $. The associated spectral sequence therefore
converges strongly, with
 $$
 E_1^{p,q}
 =
 H^q(X;\mathcal K^p)
 =
 \bigoplus_{\substack{T\subseteq E\\|T|=p}}H^q(D_T;R).
 $$
For the second equality, pushforward along the closed
embedding  $i_T $ computes cohomology on  $D_T $.
The spaces  $D_T $ are manifolds, so their sheaf and singular
cohomology agree. With the totalization convention just fixed,
 $$
 d_1\big|_{H^q(D_T;R)}
 =
 \sum_{e\notin T}(-1)^{n_T(e)}\iota_{T,e}^*,
$$

where $\iota_{T,e}:D_{T\cup\{e\}}\hookrightarrow D_T.$ There is no additional unspecified sign.
For the induced filtration on the abutment,
 $$
 E_\infty^{p,q}
 \cong
 \frac{F^pH_c^{p+q}(U;R)}
      {F^{p+1}H_c^{p+q}(U;R)}.
 $$

\smallskip
\noindent\emph{Identification with the chromatic complex.}
The equalities imposed by  $T $ identify precisely the
coordinates in each component of  $[G:T] $, giving
 $ D_T\cong M^{\pi_0(T)}\cong M^{k(T)}.$ 
A compact topological manifold is a compact ANR and hence
has the homotopy type of a finite CW complex \cite{west1977mapping}.
The projectivity assumption on  $A $ therefore gives the
K\"unneth isomorphisms
 $$
 \kappa_J:A^{\otimes J}\xrightarrow{\cong}H^*(M^J;R)
 $$
for finite sets  $J $. These isomorphisms use the Koszul
symmetry when the factors are reordered.

For a surjection  $\pi:J\to J' $, define the generalized
diagonal by
 $$
 D_\pi:M^{J'}\longrightarrow M^J, \rm{ \, and \, }
 (y_K)_{K\in J'}\longmapsto(y_{\pi(L)})_{L\in J}.
 $$
Since $ \operatorname{pr}_L D_\pi=\operatorname{pr}_{\pi(L)} $,
naturality of cross products and the diagonal description
of cup product give the identity
 $
 D_\pi^*\circ\kappa_J
 =
 \kappa_{J'}\circ\mu_\pi.
 $
The regrouping in  $\mu_\pi $ includes the Koszul signs.
In particular, this formula does not discard the signs
from moving nonadjacent homogeneous factors together.

Under the identifications  $D_T\cong M^{\pi_0(T)} $, the
inclusion  $\iota_{T,e} $ is  $D_{\pi_{T,e}} $.
Thus its pullback is  $\mu_{\pi_{T,e}} $. This is the identity
when the hyperedge meets only one component, and an iterated
cup product on the merged factors otherwise.
Together with the cube signs, this identifies
 $(E_1,d_1) $ with
 $(C_{A,\mathrm{Kos}}(G),d_{\mathrm{chr}}) $, and gives
the claimed  $E_2 $-page. The first page lies in
 $0\le p\le N $,  $0\le q\le mn $.

\smallskip
\noindent\emph{Relative cohomology and duality.}
Let  $i:D_G\hookrightarrow X $. The sequence
 $$
 0\longrightarrow j_!R_U\longrightarrow R_X
 \longrightarrow i_*R_{D_G}\longrightarrow0
 $$
is exact on stalks. Its long exact cohomology sequence
computes the sheaf cohomology of the pair  $(X,D_G) $.
The local linear model shows that  $D_G $, as well as  $X $,
is locally contractible. These spaces are paracompact, so
the natural comparison with singular cohomology
\cite{bredon1997sheaf, iversen2012cohomology} yields
 $$
 H_c^s(M_G;R)\cong H^s(M^n,D_G;R).
 $$
If  $M $ is  $R $-oriented, then  $M_G $ is an  $R $-oriented
manifold without boundary of dimension  $mn $.
Poincar\'e duality with compact supports gives
 $$
 H_c^s(M_G;R)\cong H_{mn-s}(M_G;R),
 $$
where the group on the right is ordinary singular homology.
\end{proof}

\begin{rmk}\label{rem:SS-consequences}
\begin{enumerate}
\item If  $H^*(M;R) $ is concentrated in even degrees, or  $2=0 $
in  $R $, the Koszul signs are trivial. The first page then
agrees with the strictly commutative state-sum complex of
Section~3, using cohomological degree as its internal grading.

\item
For  $M=\mathbb{CP}^{t-1} $,  $t\ge1 $, and  $R=\mathbb Z $,
 $H^*(M;\mathbb Z)=\mathbb Z[u]/(u^t), $ where  $|u|=2.$
Writing  $A_t=\mathbb Z[x]/(x^t) $ with  $\deg x=1 $, as in
Section~3, gives
 $ E_1^{p,2j}\cong C_{A_t}^{p,j}(G),$ 
$E_2^{p,2j}\cong H_{A_t}^{p,j}(G),$ and 
 $E_1^{p,2j+1}=0.$
All later odd rows vanish as well. Since  $d_r $ has
bidegree  $(r,1-r) $, the differentials with even  $r $
vanish; in particular  $E_2=E_3 $.
This parity observation alone does not prove collapse at
 $E_2 $. The term  $E_\infty^{p,2j} $ is an associated
graded piece of
 $$
 H_{\,2n(t-1)-p-2j}
       \bigl((\mathbb{CP}^{t-1})_G;\mathbb Z\bigr),
 $$
and the filtration may still have extension problems.

\item For a field  $R $, or for  $R=\mathbb Z $ with
 $H^*(M;\mathbb Z) $ free, taking the total Euler
characteristic recovers the state-sum formula
 $$
 \chi_{\mathrm{cpt}}(M_G)
 =
 \sum_{p,q}(-1)^{p+q}\operatorname{rk}_R E_1^{p,q}
 =
 \sum_{T\subseteq E}(-1)^{|T|}\chi(M)^{k(T)}
 =
 \chi_G\bigl(\chi(M)\bigr).
 $$
Here  $\operatorname{rk}_R $ means dimension when  $R $
is a field and abelian-group rank when  $R=\mathbb Z $.

\item
When  $M $ is triangulable, one may instead choose a finite
triangulation of  $M^n $ compatible with all hyperedge
diagonals. The augmented intersection complex of
simplicial cochains is exact simplex by simplex and gives
the same spectral sequence.
\end{enumerate}
\end{rmk}

\section{Comparison with the Simplicial Chromatic Constructions}
\label{sec:comparison-simplicial}

The preceding sections associate state-sum and configuration-space constructions to a hypergraph.  This section identifies the corresponding constructions for simplicial complexes with those arising from the hypergraph of minimal nonfaces.  The basic mechanism is the same in each setting: nonminimal forbidden sets are redundant.  Algebraically they can be removed by cancellation in the state cube, while geometrically their diagonals are already contained in diagonals indexed by smaller forbidden sets.

Let $S$ be a simplicial complex on vertex set $V$.  Write
$\operatorname{mnf}(S)
    = \{\sigma\subseteq V : \sigma\notin S \text{ and every proper }  $ $\text{subset of }\sigma\text{ lies in }S\}
$
for the set of minimal nonfaces, and let
$ \mathcal G_S=(V,\operatorname{mnf}(S))
$
be the associated clutter (note that, in particular, $\mathcal G_S$ contains no parallel edges).  Then $\Delta(\mathcal G_S)=S$.  Conversely, for a hypergraph $\mathcal G=(V,E)$ with no
singleton edges, the minimal nonfaces of its independence complex $\Delta(\mathcal G)$ are precisely the inclusion-minimal hyperedges of $\mathcal G$ (keeping only one copy of any parallel hyperedges).  Thus the usual correspondence between simplicial complexes and clutters is obtained by passing from a hypergraph to its inclusion-minimal hyperedges; see, for example, \cite{bretto2013hypergraph}.

\subsection{Minimal nonfaces and a state sum}\label{ssec:MNFStateSum}
The simplicial state-sum complex is indexed by all nonfaces of $S$, see Section \ref{subsec:simplicial-state-sum}.  Let
$C_{\mathcal A}^{*,\operatorname{mnf}}(S)
$
denote the \emph{minimal-nonface complex}: the cube complex obtained by using only the directions indexed by $\operatorname{mnf}(S)$, with the same local edge maps as in the full simplicial state-sum construction.  
The minimal-nonface complex is naturally a quotient
of the full simplicial state-sum complex, rather
than a subcomplex, since the differential may add
nonminimal nonfaces. The cancellation of these
redundant directions gives a quasi-isomorphism
from the full complex to the reduced complex.

\begin{prop}\label{prop:mnf-chain-identification}
For every commutative graded algebra $\mathcal A$ used in the state-sum construction, there is a canonical isomorphism of cochain complexes
$
    C_{\mathcal A}^{*}(\mathcal G_S)
    \cong
    C_{\mathcal A}^{*,\operatorname{mnf}}(S).
$
If $\mathcal A$ is graded, the isomorphism preserves the internal grading.
\end{prop}

\begin{proof}
Both complexes are indexed by subsets $T\subseteq\operatorname{mnf}(S)$.  For such a state, the connected components of the spanning hypergraph $[\mathcal G_S:T]$ agree with the connected components obtained from the union of the vertices of $S$ and the simplices in $T$.  Consequently the summand assigned to $T$ is $\mathcal A^{\otimes k(T)}$ in both constructions.  The edge maps also agree: adjoining a minimal nonface either leaves the number of components unchanged, in which case the edge map is the identity, or merges several components, in which case the corresponding tensor factors are multiplied.  After choosing the same ordering of $\operatorname{mnf}(S)$, the cube signs coincide as well.
\end{proof}

The reduction from all nonfaces to minimal nonfaces can be expressed by an explicit cancellation.  If $\sigma$ is a nonminimal nonface or redundant parallel hyperedge, we show the subcomplex generated by states containing $\sigma$ is contractible and thus can be canceled on the level of cohomology; compare the standard cancellation lemma \cite[Lemma~3.7]{bar2002khovanov}. For a finite hypergraph $\mathcal G=(V,E)$, let $\mathcal G_{\min}$ denote the clutter obtained by retaining only the inclusion-minimal hyperedges of $\mathcal G$ (retaining only one copy of parallel hyperedges).

\begin{prop}[Redundant-hyperedge cancellation]\label{prop:hypergraph-min-reduction}
For the chromatic hypergraph cohomology,
$H_{\mathcal A}^{*}(\mathcal G) \cong
H_{\mathcal A}^{*}(\mathcal G_{\min}).$
Consequently, if two hypergraphs $\mathcal G, \mathcal H$ have $\mathcal G_{min}=\mathcal H_{min}$, then their chromatic hypergraph cohomology groups are isomorphic.
\end{prop}

\begin{proof}
Suppose $\sigma, \tau \in E$ with $\sigma \neq \tau$ but $\tau \subseteq \sigma$. Let $C_{\sigma}\subseteq C_{\mathcal A}^{*}(\mathcal G)$ be the subcomplex generated by states containing $\sigma$.  
Pair each state $T$ containing $\sigma$ but not $\tau$ with $T\cup\{\tau\}$.  Because $\sigma$ already lies in the state and $\tau\subseteq\sigma$, adjoining $\tau$ does not alter the connected components; the corresponding edge map is therefore the identity.  Thus $C_{\sigma}$ is contractible.  The quotient
$ C_{\mathcal A}^{*}(\mathcal G)/C_{\sigma}$
is canonically the chromatic complex of $\mathcal G-\sigma$, with the inherited edge ordering.  The cancellation lemma therefore gives
$H_{\mathcal A}^{*}(\mathcal G)\cong H_{\mathcal A}^{*}(\mathcal G-\sigma).$ 
Removing nonminimal hyperedges or parallel copies of hyperedges one at a time proves the result.
\end{proof}

\begin{thm}\label{thm:simplicial-hypergraph-cohomology}
Let $S$ be a simplicial complex.  Then
$H_{\mathcal A}^{*}(S)
    \cong
    H_{\mathcal A}^{*,\operatorname{mnf}}(S)
    \cong
    H_{\mathcal A}^{*}(\mathcal G_S).$
\end{thm}

\begin{proof}
Recall that for a simplicial complex $S$, $H_S$ denotes its hypergraph of nonfaces. By Section \ref{subsec:hypergraph-state-sum}, $C^*_\mathcal A(S) \cong C^*_\mathcal A(H_S)$. Proposition \ref{prop:hypergraph-min-reduction} gives $H^*_\mathcal A(H_S) \cong H^*_\mathcal A((H_S)_{min}) = H^*_\mathcal A(\mathcal G_S)$, and Proposition \ref{prop:mnf-chain-identification} identifies the latter complex with $C_A^{*,mnf}(S).$
\end{proof}

\begin{cor}\label{cor:hypergraph-independence-cohomology}
For every finite hypergraph $\mathcal G$ with no singleton hyperedges,
$H_{\mathcal A}^{*}(\mathcal G)
    \cong H_{\mathcal A}^{*}(\Delta(\mathcal G)).$
\end{cor}
\begin{proof}
The hypergraph of minimal nonfaces of $\Delta(\mathcal G)$ is exactly $\mathcal G_{\min}$.  Apply Proposition~\ref{prop:hypergraph-min-reduction} and Theorem~\ref{thm:simplicial-hypergraph-cohomology}.
\end{proof}

The hypergraph-of-nonfaces perspective also applies at the configuration space level. Cooper--de Silva--Sazdanovi\'c define the simplicial configuration space by
$ M_S
    =M^{\times n}\setminus
\bigcup_{\sigma\in\Delta^V\setminus S}D_{\sigma},
$
where
$ D_{\sigma}
    =\{(x_1,\ldots,x_n)\in M^{\times n}:x_i=x_j\text{ for all }v_i,v_j\in\sigma\}
$
\cite{CDS2019}.  The apparent difference between this definition and the hypergraph configuration space disappears after passing to minimal nonfaces.

\begin{prop}\label{prop:config-min-reduction}
Let $M$ be a manifold, $\mathcal G$ a finite hypergraph with $\mathcal G_{\min}$ its clutter of inclusion-minimal hyperedges.  Then
$ M_{\mathcal G}=M_{\mathcal G_{\min}}.$ 
In particular, for every simplicial complex $S$, $ M_S=M_{\mathcal G_S}.$
\end{prop}

\begin{proof}
If $\tau\subseteq\sigma$, then
$D_{\sigma}\subseteq D_{\tau},$
because equality of all coordinates indexed by $\sigma$ implies equality of those indexed by $\tau$.  Every nonminimal hyperedge contains an inclusion-minimal hyperedge, so deleting the diagonals indexed by nonminimal hyperedges does not remove any additional points.  Thus
$\displaystyle \bigcup_{e\in E(\mathcal G)}D_e =\bigcup_{e\in E(\mathcal G_{\min})}D_e.$ 
For a simplicial complex $S$, every nonface contains a minimal nonface, and the same argument gives
$\displaystyle\bigcup_{\sigma\notin S}D_{\sigma}
    =\bigcup_{\tau\in\operatorname{mnf}(S)}D_{\tau}.$
Taking complements proves the result.
\end{proof}

This geometric identity descends to chromatic polynomials by passing through Euler characteristics. 

\begin{thm}\label{thm:simplicial-equals-hypergraph-polynomial}
For every finite simplicial complex $S$,
$\chi_c(S,t)=\chi_{\mathcal G_S}(t).$
Equivalently, for every finite hypergraph $\mathcal G$ with no singleton hyperedges,
$ \chi_{\mathcal G}(t)=\chi_c(\Delta(\mathcal G),t).$
\end{thm}

\begin{proof}
Let $M = \mathbb C \mathbb P^{t-1}$. By Proposition~\ref{prop:config-min-reduction}, we have that on the level of configuration spaces, $M_S=M_{\mathcal G_S}$. But by definition $\chi_c(S,t) = \chi_c(M_S)$, and by Theorem~\ref{thm:hypergraph-config-chromatic}, $\chi_{\mathcal G_S}(t)=\chi(M_{\mathcal G_S})$. So these polynomials are determined by Euler characteristics of the same configuration space, so they agree at every evaluation, so they are the same polynomial.

  The second identity follows because the inclusion-minimal hyperedges of $\mathcal G$ are the minimal nonfaces of $\Delta(\mathcal G)$, while nonminimal hyperedges impose no additional diagonals on the configuration space.
\end{proof}
This equivalence of chromatic polynomials yields an easy combinatorial interpretation of the simplicial chromatic polynomial $\chi_c(S,t)$.

\begin{prop}\label{prop:57mnf}
    Let $S$ be a simplicial complex. Then $\chi_c(S,t)$ counts colorings of $V(S)$ for which no minimal nonface is monochromatic.
\end{prop}

\begin{proof}
    By definition, $\chi_{\mathcal G_S}(t)$ counts colorings $c: V(\mathcal G_S) \to [t]$ such that no hyperedge is monochromatic. But the hyperedges of $\mathcal G_S$ are simply the minimal nonfaces of $S$, so $\chi_{\mathcal G_S}(t)$ counts colorings of the vertices of $S$ such that no minimal nonface is monochromatic. And $\chi_c(S,t)=\chi_{\mathcal G_S}(t)$ by the previous theorem, so the result holds.
\end{proof}

\begin{prop}[State-sum formula for the simplicial chromatic polynomial]
\label{prop:simplicial-state-sum}
Let $S$ be a simplicial complex on vertex set $V$, and let
$\mathcal{G}_S$ be the clutter whose hyperedges are the minimal
nonfaces of $S$. For a subset
$T \subseteq \operatorname{mnf}(S)$, let $k(T)$ denote the number of
connected components of the spanning subhypergraph
$[\mathcal{G}_S:T]$. Then 
$\chi_c(S,t) = \sum_{T \subseteq \operatorname{mnf}(S)} (-1)^{|T|} t^{k(T)}.$
\end{prop}
\begin{proof}
By the identification
$\chi_c(S,t)=\chi_{\mathcal{G}_S}(t),$
the result follows immediately from the state-sum formula for the
chromatic polynomial of a hypergraph,
$\chi_{\mathcal{G}}(t)=
\sum_{T \subseteq E(\mathcal{G})}
(-1)^{|T|} t^{k(T)}.$
Since $E(\mathcal{G}_S)=\operatorname{mnf}(S)$,
the stated formula follows.
\end{proof}

This state-sum gives immediate combinatorial significance to one particular coefficient of the polynomial. 

\begin{cor}\label{cor:second-coeff}
    Let $S$ be a simplicial complex on $n$ vertices. Then
      $$[t^{n-1}]\,\chi_c(S,t) = -\#\{\text{missing edges of } S\},$$
    where a missing edge is a $2$-element subset of $V(S)$ that is not a face of $S$.
\end{cor}

\begin{proof} 
    Every vertex is a face of $S$, so every $2$-element nonface is a minimal nonface.
    By Proposition~\ref{prop:simplicial-state-sum}, $\chi_c(S,t)=\sum_{T\subseteq \mathrm{mnf}(S)}(-1)^{|T|}t^{k(T)}$,
    so the coefficient of $t^{n-1}$ is $\sum (-1)^{|T|}$ over the states $T$ with $k(T)=n-1$.
    A state has $n-1$ components exactly when its hyperedges together merge exactly two
    vertices. Since $\mathcal{G}_S$ is a clutter, this happens precisely when $T=\{e\}$
    for a single $2$-element minimal nonface $e$, since a hyperedge of size at least $3$, or two
    distinct hyperedges, merges at least three vertices. Each such state contributes
    $(-1)^1=-1$, and the $2$-element minimal nonfaces are exactly the missing edges of $S$.
\end{proof}

Corollary~\ref{cor:second-coeff} is the simplicial analogue of the classical fact that
    the coefficient of $t^{n-1}$ in the chromatic polynomial of a graph $G$ is $-|E(G)|$;
    see, e.g., \cite[Chapter~5, Exercise~18]{Diestel}. Indeed, if $S=\Delta(G)$ is the
    independence complex of $G$, then the missing edges of $S$ are exactly the edges of $G$,
    and Proposition~\ref{CdSS65} recovers the graph statement.

\subsection{A face-partition expansion} The minimal-nonface description above records which subsets are forbidden. Next, we give a complementary description of the simplicial chromatic polynomial $\chi_c(S,t)$ in terms of the allowed subsets, the faces of $S$.

\begin{prop}
    Let $S$ be a simplicial complex. Then $\chi_c(S,t)$ counts the number of colorings of $V(S)$ such that every fiber of the coloring (i.e., every group of vertices of a particular color) is a face of $S$.
\end{prop}

\begin{proof}
 By Proposition~\ref{prop:57mnf}, a coloring $c$ of $V(S)$ is counted by
    $\chi_c(S,t)$ if and only if no minimal nonface is monochromatic. Since every nonface
    contains a minimal nonface, this holds if and only if no nonface is monochromatic,
    that is, if and only if every color class $c^{-1}(j)$ is a face of $S$.
\end{proof}

This allowed-faces perspective yields a state-sum formula for $\chi_c(S)$ in terms of partitions of $V(S)$. First, a definition:

\begin{defi}\label{def:compatible-partition}
    A set partition $\pi$ of $V(S)$ is \textbf{$S$-compatible} if every block of $\pi$ is a face of $S$. We denote by $\Pi_S$ the collection of $S$-compatible partitions.
\end{defi}

\begin{thm}\label{thm:face-partition-sum}
Let $S$ be a simplicial complex, and $\Pi_S$ the collection of set partitions of $V(S)$ whose blocks are all faces of $S$. Then $\chi_c(S,t)=\displaystyle  \sum_{\pi \in \Pi_S} (t)_{|\pi|}$  where $(t)_k = t(t-1) \cdots (t-k+1)$ denotes the falling factorial.
\end{thm}

\begin{proof}
    An $S$-compatible coloring uniquely determines an $S$-compatible partition by assigning each fiber of the coloring (which is guaranteed to be a face of $S$) as one of the blocks of the partition. Each such partition, however, can arise from multiple colorings. Given an $S$-compatible partition $\pi$ and $t$ colors, we can color the first block in $t$ ways, the second in $t-1$ ways, up to the last block in $t-|\pi|+1$ ways. These choices are independent, and so $\pi$ arises from $t(t-1) \cdots (t-|\pi|+1) = (t)_{|\pi|}$ different colorings, and thus contributes that many colorings to the sum. 
\end{proof}

Theorem~\ref{thm:face-partition-sum} is the hypergraph analogue, applied to $\mathcal{G}_S$,
of the classical falling-factorial expansion of the chromatic polynomial
\cite[Theorem~15]{Read68}; see also \cite[Eq.~(5.38)]{dong2020polynomials}. The coefficients
are those of Korfhage's $\sigma$-polynomial \cite{Kor78}; see also \cite{Bre92}.

By grouping the sum in the previous theorem by $|\pi|$ we obtain the following corollary.

\begin{cor}
    Let $S$ be a simplicial complex. Then $\chi_c(S,t)=\displaystyle \sum_{k=1}^{|V(S)|} a_k(t)_{k}$ 
    where $a_k$ is the number of $S$-compatible partitions with $k$ blocks.
\end{cor}

Thus, writing the simplicial chromatic polynomial in a falling-factorial basis gives combinatorially meaningful coefficients, counting the number of $S$-compatible partitions of $V(S)$ with a fixed number of blocks.

\subsection{Matchings on graphs and hypergraphs} This face-partition interpretation of the simplicial chromatic polynomial yields strong connections with the theory of matchings on graphs and hypergraphs.

\begin{defi} \label{def:matching} 
    A \textbf{matching} on a hypergraph $\mathcal G = (V,E)$ is a collection $\mathcal M \subseteq E$ of edges of $\mathcal G$ such that any two edges in $\mathcal M$ are disjoint.
\end{defi}

Now let $S$ be a simplicial complex, and let $F_{>1}(S)$ be the hypergraph of all non-singleton faces of $S$. Note that matchings on $F_{>1}(S)$ are in one-to-one correspondence with face partitions of $S$ by adjoining non-covered vertices as singleton blocks. For a matching $\mathcal M$, the corresponding face partition will have $n- \sum_{\sigma \in \mathcal M} (|\sigma|-1)$ blocks, because each edge $\sigma \in \mathcal M$ collapses $|\sigma|$ vertices into one block, thus reducing the block count by $|\sigma|-1$. Thus, applying Theorem~\ref{thm:face-partition-sum} gives another sum for $\chi_c(S,t)$ in terms of matchings.

\begin{prop}\label{prop:15}
    Let $S$ be a simplicial complex, and $\mathbb{M}$ the collection of matchings on $F_{>1}(S)$. Then $\chi_c(S,t) = \sum_{\mathcal M \in \mathbb{M}}(t)_{n-\sum_{\sigma\in\mathcal M}(|\sigma|-1)}$
\end{prop}

\begin{proof}
    Apply Theorem~\ref{thm:face-partition-sum}, together with the fact that there is a one-to-one correspondence between matchings on $F_{>1}$ and partitions $\pi \in \Pi_S$.
\end{proof}

This sum becomes particularly amenable when we take our simplicial complex to be a graph $G$, considered as a 1-dimensional complex, where all faces contain at most 2 vertices. Now every edge in a matching on $G$ has exactly two vertices, so the sum greatly simplifies.

\begin{cor}\label{cor:graph-matchings}
    Let $G$ be a graph on $n$ vertices, regarded as a one-dimensional simplicial complex,
    and let $\mathbb{M}$ be the collection of matchings on $G$. Then
    $$\chi_c(G,t)=\sum_{\mathcal{M}\in\mathbb{M}} (t)_{n-|\mathcal{M}|}.$$
\end{cor}

\begin{proof}
    Every face of $G$ with more than one vertex is an edge, so $|\sigma|-1=1$ for every
    $\sigma\in \mathcal{M}$. Apply Proposition~\ref{prop:15}.
\end{proof}

\begin{cor}\label{thm:graph-matching-numbers}
    Let $G$ be a graph on $n$ vertices, regarded as a one-dimensional simplicial complex,
    and let $m_r(G)$ denote the number of matchings of $G$ with $r$ edges. Then
    $$\chi_c(G,t)=\sum_{r \geq 0} m_r(G)\,(t)_{n-r}.$$
\end{cor}

\begin{proof}
    Group the sum in Corollary~\ref{cor:graph-matchings} by the cardinality of the matchings.
\end{proof}

\begin{rmk}\label{rem:matching-literature}
    Here $\chi_c(G,t)$ is the simplicial chromatic polynomial of $G$ viewed as a
    one-dimensional complex. It is \emph{not} the ordinary chromatic polynomial $\chi_G(t)$.
    For example, $\chi_c(K_3,t)=t^3-t$, whereas $\chi_{K_3}(t)=t(t-1)(t-2)$.
    The minimal nonfaces of $G$ are its non-edges together with its triangles.

    If $G$ is triangle-free, the only minimal nonfaces are the non-edges, so
    $\mathcal{G}_G=\overline{G}$ and $\chi_c(G,t)=\chi_{\overline{G}}(t)$. In this case
    Corollary~\ref{thm:graph-matching-numbers} is the theorem of Farrell and
    Whitehead~\cite{FW92}: the coefficients of the chromatic polynomial of $\overline{G}$
    in the falling-factorial basis are the matching numbers of $G$. Equivalently, the
    $\sigma$-polynomial of $\overline{G}$ \cite{Kor78} is, up to reversal of coefficients,
    the matching generating polynomial of $G$; compare the matching polynomial of Godsil
    and Gutman~\cite{GG81}. Luna-Olivera, Merino and Ram\'irez-Ib\'a\~nez~\cite{LMR19}
    extend the Farrell--Whitehead connection to arbitrary graphs.

    The simplicial point of view gives another way to drop the triangle-free hypothesis.
    Replace $\chi_{\overline{G}}$ by $\chi_c(G,t)$, which is the chromatic polynomial of
    the hypergraph whose hyperedges are the non-edges and the triangles of $G$. 
    The identity holds for every graph $G$: its non-singleton faces are
exactly its edges, so $G$-compatible partitions correspond to matchings
by adjoining unmatched vertices as singleton blocks. Apply
Theorem~\ref{thm:face-partition-sum}. 
    Both identities are instances of the classical
    expansion of a chromatic polynomial in falling factorials
    \cite[Theorem~15]{Read68}, \cite[Eq.~(5.38)]{dong2020polynomials}.
\end{rmk}

Thus the falling-factorial coefficients of $\chi_c(G,t)$ are exactly the matching numbers
of $G$. Since $\{(t)_k\}_{k\ge 0}$ is a basis of $\mathbb{Q}[t]$, the polynomial
$\chi_c(G,t)$ determines the whole matching sequence $(m_r(G))_{r\ge0}$. This lets us
express properties of matchings in $G$ as properties of its simplicial chromatic polynomial.

\begin{prop}\label{prop:matching-number-divisibility}
    Let $G$ be a graph on $n$ vertices, and let $\nu(G)$ be its matching number, i.e.,
    the maximum cardinality of a matching in $G$. Then for $0 \leq m \leq n$,
    $$(t)_{n-m} \mid \chi_c(G,t) \iff m \geq \nu(G)$$
    with divisibility in $\mathbb Q [t]$.
\end{prop}

\begin{proof}
 Corollary~\ref{thm:graph-matching-numbers} 
 gives      $\chi_c(G,t)=\displaystyle \sum_{r=0}^{\nu} m_r(G)\,(t)_{n-r},$ where $\nu=\nu(G)$.
    Since $(t)_{n-r}=(t)_{n-\nu}\,(t-n+\nu)_{\nu-r}$ for $0\le r\le\nu$, we get the 
    factorization
    $\chi_c(G,t) = (t)_{n-\nu}\, Q(t), $ and $Q(t)=\displaystyle \sum_{r=0}^{\nu} m_r(G)\,(t-n+\nu)_{\nu-r}.$

    Suppose $m \geq \nu$. Then $n-m\le n-\nu$, so $(t)_{n-m}\mid(t)_{n-\nu}$, and the
    factorization shows that $(t)_{n-m}\mid\chi_c(G,t)$.

    Conversely, suppose $m < \nu$. At $t=n-\nu$, every term of $Q$ with $r<\nu$ vanishes,
    since then $(0)_{\nu-r}=0$. The term with $r=\nu$ equals $m_\nu(G)$, so
    $Q(n-\nu)=m_\nu(G)>0$. Hence $t-(n-\nu)$ does not divide $Q(t)$, and so
    $(t)_{n-\nu+1}=(t)_{n-\nu}\,(t-n+\nu)$ does not divide $\chi_c(G,t)$. Since $m<\nu$,
    we have $n-m\ge n-\nu+1$, so $(t)_{n-\nu+1}$ divides $(t)_{n-m}$. Therefore
    $(t)_{n-m}$ does not divide $\chi_c(G,t)$.
\end{proof}

\begin{cor}\label{cor:perfect-matching}
    Let $G$ be a graph with $n\ge 2$ vertices. Then $G$ has a \textbf{perfect} matching
    (one which covers every vertex of $G$) if and only if $n$ is even and
    $(t)_{n/2+1} \nmid \chi_c(G,t)$.
\end{cor}

\begin{proof}
    Suppose $G$ has a perfect matching. Every vertex lies in exactly one edge of the
    matching, and each edge contains two vertices, so $n$ is even and the matching has
    $\frac{n}{2}$ edges. No matching can have more than $\frac n2$ edges, so
    $\nu(G)=\frac{n}{2}$. Applying Proposition~\ref{prop:matching-number-divisibility}
    with $m=\frac n2-1<\nu(G)$ gives $(t)_{n-(n/2-1)} = (t)_{n/2+1} \nmid \chi_c(G,t)$.

    Conversely, suppose $n$ is even and $(t)_{n/2+1} \nmid \chi_c(G,t)$. By
    Proposition~\ref{prop:matching-number-divisibility} with $m=\frac n2-1$, we have
    $\frac{n}{2}-1 < \nu(G)$, so $\nu(G) \geq \frac{n}{2}$. Since a matching has at
    most $\frac n2$ edges, $\nu(G) = \frac{n}{2}$, and $G$ has a perfect matching.
\end{proof}

\begin{exam}\label{exam:minimal-diagonal-redundancy}
Let $S$ be the simplicial complex on $\{1,2,3\}$ whose maximal faces are $\{1,3\}$ and
$\{2,3\}$. Its nonfaces are $\{1,2\}$ and $\{1,2,3\}$, while
$\operatorname{mnf}(S)=\{\{1,2\}\}$. Since $D_{123}\subseteq D_{12}$,
$$M_S=M^3\setminus(D_{12}\cup D_{123})=M^3\setminus D_{12}=M_{\mathcal G_S}.$$
Moreover $\mathcal G_S$ is a single ordinary edge together with an isolated vertex, and
hence $\chi_c(S,t)=\chi_{\mathcal G_S}(t)=t^2(t-1)$. This exhibits the redundancy of
nonminimal nonfaces in both the geometric and the coloring constructions.  
The same polynomial is recovered from the faces of $S$. The non-singleton faces are
$\{1,3\}$ and $\{2,3\}$, which intersect, so the matchings of $F_{>1}(S)$ are
$\emptyset$, $\{\{1,3\}\}$ and $\{\{2,3\}\}$. Proposition~\ref{prop:15}
gives
$ \chi_c(S,t)=(t)_3+2\,(t)_2=t(t-1)(t-2)+2t(t-1)=t^2(t-1),$
in agreement with the minimal-nonface computation.
\end{exam} 

\subsection{Behavior under simplicial operations}

The hypergraph interpretation gives short combinatorial proofs of two identities established geometrically in \cite[Corollaries~6.6--6.7]{CDS2019}.

\begin{prop}[Join multiplicativity]\label{prop:join-multiplicativity}
Let $S_1$ and $S_2$ be simplicial complexes on disjoint vertex sets.  Then
$ \chi_c(S_1*S_2,t)= \chi_c(S_1,t)\chi_c(S_2,t).
$
\end{prop}

\begin{proof}
A subset of $V(S_1)\sqcup V(S_2)$ is a minimal nonface of $S_1*S_2$ precisely when it is a minimal nonface of one of the two factors.  Hence
$\mathcal G_{S_1*S_2} =
    \mathcal G_{S_1}\sqcup\mathcal G_{S_2}. $
The chromatic polynomial is multiplicative under disjoint union of hypergraphs, so Theorem~\ref{thm:simplicial-equals-hypergraph-polynomial} gives the result.
\end{proof}

\begin{cor} [Cone] \label{cor:cone}
    Let $S$ be a simplicial complex, and let $\operatorname{cone}(S)$ be the join of $S$ with a single vertex, $S * \{v\}$. Then $\chi_c(\operatorname{cone}(S),t) = t \cdot \chi_c(S,t)$.
\end{cor}

\begin{proof}
    For the one-vertex simplicial complex $\{v\}$, we may choose any of $t$ colors for its lone vertex, so $\chi_c(\{v\},t) = t$. Then apply Proposition~\ref{prop:join-multiplicativity}.
\end{proof}

\begin{prop}[Adjoining an isolated vertex]\label{prop:isolated-vertex}
Let $S$ be a simplicial complex and let $v$ be a new isolated vertex.  Then
$
    \chi_c(S\sqcup\{v\},t)
    =
    t\,\chi_c(S,t-1).
$
\end{prop}

\begin{proof}
The minimal nonfaces of $S\sqcup\{v\}$ consist of the minimal nonfaces of $S$ together with the $2$-element sets $\{v,w\}$ for $w\in V(S)$.  In a proper coloring of the corresponding clutter, the color assigned to $v$ cannot occur on any vertex of $S$.  There are $t$ choices for that color and then $\chi_c(S,t-1)$ compatible colorings of $S$ using the remaining $t-1$ colors.  The formula follows.
\end{proof}

\begin{rmk}
    The comparison in this section is therefore controlled entirely by minimal nonfaces.  For a simplicial complex $S$, the same clutter $\mathcal G_S$ governs the reduced state-sum cohomology, the configuration space, and the chromatic polynomial.  The complementary face-partition and matching description indicated above records the same polynomial from the opposite, ``allowed-face'' point of view.
\end{rmk}

\section{The Simplicial Chromatic Coloring Complex}
\label{sec:simplicial-coloring-complex}

Coloring ideals and coloring complexes provide an
algebraic and combinatorial interpretation of the
chromatic polynomial. Steingr\'imsson introduced these
constructions for graphs \cite{steingrimsson2001coloring}, and they were
extended to hypergraphs by Breuer, Dall, and Kubitzke
\cite{breuer2012hypergraph}. Through the identification
$\chi_c(S,t)=\chi_{G_S}(t)$, the hypergraph coloring
complex of $G_S$ gives a natural coloring complex
for the simplicial chromatic polynomial.

For certain families of simplicial complexes, Park
\cite{park2022simplicial} relates normalized simplicial chromatic
polynomials to Hilbert--Poincar\'e series of auxiliary Stanley--Reisner
rings. These formulas express the polynomial through the $h$-vector
of an auxiliary complex. In contrast,
the construction considered here applies to every
simplicial complex $S$ and identifies its coloring
complex with the hypergraph coloring complex of
$G_S$. The associated coloring ideal $K_S$ satisfies
$
\operatorname{HF}_{K_S}(d)=\chi_c(S,d+1)
$
for every $d\geq 0$. Thus the two approaches provide
complementary algebraic interpretations of the
simplicial chromatic polynomial.

\subsection{Chains, ordered partitions, and the coloring ideal}

\begin{defi}
A subset $B\subseteq[n]$ is called \textbf{$S$-stable} if it contains no nonface of $S$.  Equivalently, $B$ is $S$-stable if and only if $B\in S$.
\end{defi}

A chain
$ \emptyset=X_0\subsetneq X_1\subsetneq\cdots\subsetneq X_k\subsetneq X_{k+1}=[n]
$ with $ Y_i=X_i\setminus X_{i-1}$ determines an ordered set partition  
$ Y_1\mid Y_2\mid\cdots\mid Y_{k+1}.$ 
Conversely, every ordered set partition determines such a chain by taking successive unions.  This is the standard correspondence used in the graph coloring complex of Steingr\'{i}msson and Jonsson and in the hypergraph coloring complex of Breuer--Dall--Kubitzke \cite{steingrimsson2001coloring,JONSSON2005,breuer2012hypergraph}.

\begin{defi}\label{def:simplicial-coloring-complex}
The \textbf{simplicial coloring complex} $\Delta_S$ is the simplicial complex whose faces are chains
$
    \emptyset=X_0\subsetneq X_1\subsetneq\cdots\subsetneq X_k\subsetneq X_{k+1}=[n]
$
for which at least one component $Y_i=X_i\setminus X_{i-1}$ is not $S$-stable.  Equivalently, at least one block $Y_i$ contains a minimal nonface of $S$.
\end{defi}

\begin{prop}\label{prop:coloring-complex-hypergraph-identification}
For every simplicial complex $S$,
$
    \Delta_S=\Delta_{\mathcal G_S},
$
where the right-hand side is the hypergraph coloring complex of \cite{breuer2012hypergraph}.
\end{prop}

\begin{proof}
By definition, a face of $\Delta_{\mathcal G_S}$ is an ordered partition having a block that contains a hyperedge of $\mathcal G_S$ \cite[Definition~2]{breuer2012hypergraph}.  The hyperedges of $\mathcal G_S$ are  the minimal nonfaces of $S$.  Hence such a block is precisely a component that is not a face of $S$, which is the defining condition for $\Delta_S$.
\end{proof}

As with the coloring complex, Steingrímsson’s coloring ideal \cite{steingrimsson2001coloring} extends to simplicial complexes by replacing edges with minimal nonfaces. Let $\mathbf{k}$ be a field, and set
$P=\mathbf{k}[x_T : T\subseteq[n]],  $ $
I_{\mathrm{inc}}=\bigl(x_Tx_U : T\not\subseteq U $ and $ U\not\subseteq T\bigr),$ $
R=P/I_{\mathrm{inc}}.$ 
Thus the nonzero monomials of $R$ are supported on chains in the Boolean lattice.
This is the ring used by Steingr\'imsson in the graph case \cite{steingrimsson2001coloring}.

\begin{defi}\label{def:simplicial-coloring-ideal}
A nonzero monomial
$
    M=x_{T_1}^{e_1}\cdots x_{T_r}^{e_r}\in R,
    \qquad
    T_1\subsetneq\cdots\subsetneq T_r,
    \quad e_i>0,
$
is an \textbf{$S$-coloring monomial} if, after setting $T_0=\emptyset$ and $T_{r+1}=[n]$, every component
$
    T_i\setminus T_{i-1},\qquad 1\leq i\leq r+1,
$
is a face of $S$.  The \textbf{simplicial coloring ideal} $K_S\subseteq R$ is the ideal consisting of the $\mathbf k$-span of $S$-coloring monomials.
\end{defi}

The condition is stable under multiplication in $R$: multiplication by a comparable variable only refines one component into smaller subsets, which remain faces because $S$ is a simplicial complex; multiplication by an incomparable variable gives zero.  Hence Definition~\ref{def:simplicial-coloring-ideal} indeed defines an ideal.

\begin{thm}[Simplicial coloring-ideal bijection]\label{thm:coloringbij}
Let $S$ be a simplicial complex on $[n]$.  For every $d\geq0$, the degree-$d$ monomials of $K_S$ are in bijection with the $S$-compatible colorings of $V(S)$ with $d+1$ colors.  Consequently,
$
    \operatorname{HF}_{K_S}(d)=\chi_c(S,d+1)
$
for every $d\geq0$.
\end{thm}

\begin{proof}
The proof is the direct analogue of Steingr\'{i}msson's coloring-monomial correspondence \cite[Theorem~9]{steingrimsson2001coloring}.  Let
$M=x_{T_1}^{e_1}\cdots x_{T_r}^{e_r}\in K_S,
 $ $\sum_{j=1}^r e_j=d,
$ with $T_1\subsetneq\cdots\subsetneq T_r$.  Set $T_0=\emptyset$ and $T_{r+1}=[n]$.  For $1\leq j\leq r$, assign the color
$ 1+\sum_{a<j}e_a$ to the vertices of $T_j\setminus T_{j-1}$, and assign color $d+1$ to the vertices of $[n]\setminus T_r$.  Empty components are ignored.  Every nonempty color class is a face of $S$ by Definition~\ref{def:simplicial-coloring-ideal}, so the resulting coloring is $S$-compatible.

Conversely, let $c:[n]\to[d+1]$ be $S$-compatible.  Write the colors that actually occur as
$1\leq i_1<i_2<\cdots<i_s\leq d+1, $ 
let $C_{i_j}=c^{-1}(i_j)$, and put
$ U_j=C_{i_1}\cup\cdots\cup C_{i_j}. $
The corresponding monomial is $
    x_{\emptyset}^{\,i_1-1}
    \left(\prod_{j=1}^{s-1}x_{U_j}^{\,i_{j+1}-i_j}\right)
    x_{[n]}^{\,d+1-i_s},$ 
with factors of exponent $0$ omitted.  Its degree is
$(i_1-1)+\sum_{j=1}^{s-1}(i_{j+1}-i_j)+(d+1-i_s)=d. $
Its successive components are precisely the nonempty color classes $C_{i_j}$, all of which are faces of $S$.  Thus it lies in $K_S$.  The two constructions are inverse to one another.
\end{proof}

\begin{cor}\label{cor:coloring-ideal-hilbert}
The Hilbert polynomial of $K_S$ is
$
    \operatorname{HP}_{K_S}(d)=\chi_c(S,d+1).
$
In fact, the equality already holds at the level of Hilbert functions for every $d\geq0$.
\end{cor}

\begin{rmk}
    The ordered color classes of Theorem~\ref{thm:coloringbij} are the ordered version of $S$-compatible partitions of $V(S)$. Forgetting the order and choosing distinct colors for the blocks gives $\chi_c(S,t) = \sum_{\pi \in \Pi_S} (t)_{|\pi|}$ as in Theorem~\ref{thm:face-partition-sum}. Thus, there is a neat correspondence between the coloring-ideal interpretation and matching-expansion interpretation of $\chi_c(S,t)$.
\end{rmk}

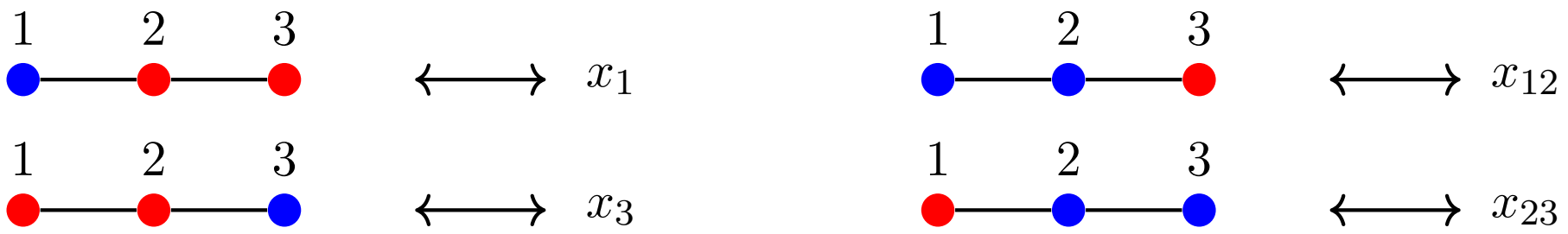
\begin{figure}[h]
    \centering
    \begin{tikzpicture}

    \node[circle, fill=blue, scale=0.7, label=$1$] (1) at (0, 0) {};
    \node[circle, fill=red,scale=0.7, label=$2$] (2) at (1, 0) {};
    \node[circle, fill=red, scale=0.7, label=$3$] (3) at (2, 0) {};
    
    \path[draw, thick]
    (1) edge node {} (2)
    (2) edge node {} (3);
    
    \node[circle, fill=red, scale=0.7, label=$1$] (4) at (0, -1) {};
    \node[circle, fill=red, scale=0.7, label=$2$] (5) at (1, -1) {};
    \node[circle, fill=blue, scale=0.7, label=$3$] (6) at (2, -1) {};
    
    \path[draw, thick]
    (4) edge node {} (5)
    (5) edge node {} (6);
    
    \node[circle, fill=blue, scale=0.7, label=$1$] (7) at (7, 0) {};
    \node[circle, fill=blue, scale=0.7, label=$2$] (8) at (8, 0) {};
    \node[circle, fill=red, scale=0.7, label=$3$] (9) at (9, 0) {};
    
    \path[draw, thick]
    (7) edge node {} (8)
    (8) edge node {} (9);
    
    \node[circle, fill=red, scale=0.7, label=$1$] (10) at (7, -1) {};
    \node[circle, fill=blue, scale=0.7, label=$2$] (11) at (8, -1) {};
    \node[circle, fill=blue, scale=0.7, label=$3$] (12) at (9, -1) {};
    
    \path[draw, thick]
    (10) edge node {} (11)
    (11) edge node {} (12);
  
    \draw[<->, thick] (3, 0) -- (4, 0);
    \draw[<->, thick] (3, -1) -- (4, -1);
    \draw[<->, thick] (10, 0) -- (11, 0);
    \draw[<->, thick] (10, -1) -- (11, -1);
    
    \node[] (13) at (4.5, 0) {$x_1$};
    \node[] (13) at (4.5, -1) {$x_3$};
    \node[] (13) at (11.5, 0) {$x_{12}$};
    \node[] (13) at (11.5, -1) {$x_{23}$};
\end{tikzpicture}
    \caption{Bijection between $S$-compatible colorings with $2$ colors and degree $1$ monomials in $K_{L_3}$}
    \label{fig:monomialcoloringbij}
\end{figure}
\begin{exam}\label{ex:coloringcomplex}
Let $S=L_3$ be the path $1$--$2$--$3$, regarded as a one-dimensional simplicial complex.  Its unique \emph{minimal} nonface is $\{1,3\}$; the full set $\{1,2,3\}$ is also a nonface.  A vertex of $\Delta_S$ corresponds to a proper nonempty subset $X\subsetneq[3]$ for which either $X$ or $[3]\setminus X$ is a nonface.  This occurs precisely for $ X=\{2\} $and $ X=\{1,3\}.$
Any chain of length two yields three singleton components, all of which are faces of $S$, so no $1$-simplex occurs.  Hence $\Delta_{L_3}$ consists of two isolated vertices, labeled $2$ and $13$. The degree-one coloring monomials are exactly
$ x_1, x_3, x_{12}, x_{23}, $
so $ K_{L_3}=\langle x_1,x_3,x_{12},x_{23}\rangle.$ 
There are correspondingly four $L_3$-compatible colorings with two colors: vertices $1$ and $3$ must receive different colors, while vertex $2$ is arbitrary. Figure~\ref{fig:monomialcoloringbij} illustrates
the correspondence from Theorem \ref{thm:coloringbij} between
the four $L_3$-compatible colorings with two colors
and the degree-one monomials of $K_{L_3}$.
\end{exam}

\subsection{The coloring complex is stronger than the polynomial}

For fixed $n=|V(S)|$, the isomorphism type of the coloring complex
$\Delta_S$ determines $\chi_c(S,t)$. Indeed, its face numbers count
ordered partitions with a forbidden block and hence determine
$t^n-\chi_c(S,t)$; compare \cite{breuer2012hypergraph}. Applying Proposition~\ref{prop:coloring-complex-hypergraph-identification} and Theorem~\ref{thm:simplicial-equals-hypergraph-polynomial}, the isomorphism type of $\Delta_S$ therefore determines $\chi_c(S,t)$. 
The converse fails even for complexes on the same number of vertices.

\begin{figure}[ht!]
\begin{subfigure}{.48\textwidth}
  \centering
  \begin{tikzpicture}
    \node[circle, fill=black, scale=0.7, label=$1$] (1) at (2, 0) {};
    \node[circle, fill=black, scale=0.7, label=$2$] (2) at (1, 1) {};
    \node[circle, fill=black, scale=0.7, label=$3$] (3) at (0, 0) {};
    \node[circle, fill=black, scale=0.7, label=$4$] (4) at (3.5, 0) {};
    
    \path[draw, thick]
    (1) edge node {} (2)
    (1) edge node {} (3)
    (1) edge node {} (4);
    \end{tikzpicture}  
  \caption{$G_1$}
  \label{fig:G1}
\end{subfigure}
\begin{subfigure}{.48\textwidth}
  \centering
  \begin{tikzpicture}
    \node[circle, fill=black, scale=0.7, label=$1$] (V1) at (2, 0) {};
    \node[circle, fill=black, scale=0.7, label=$4$] (V4) at (3.5, 0) {};
    \node[circle, fill=black, scale=0.7, label=$3$] (V3) at (0, 0) {};
    \node[circle, fill=black, scale=0.7, label=$2$] (V2) at (1, 1) {};
    
    \path[draw, thick]
    (V1) edge node {} (V2)
    (V1) edge node {} (V3)
    (V2) edge node {} (V3);
  
    \end{tikzpicture}
  \caption{$G_2$}
  \label{fig:G2}
\end{subfigure}
    \caption{Simplicial complexes $G_1,G_2$ from \cite{CDS2019} with identical
simplicial chromatic polynomials. Their coloring complexes are
nonisomorphic. Their integral $A_2$-chromatic cohomology and the
compactly supported integral cohomology of their configuration spaces
in $\mathbb{CP}^1$ also differ, see Proposition~\ref{prop:integral-a2-counterexample} and
Corollary~\ref{cor:cp1-integral-counterexample}. }
    \label{fig:cosimplchrom}
\end{figure}
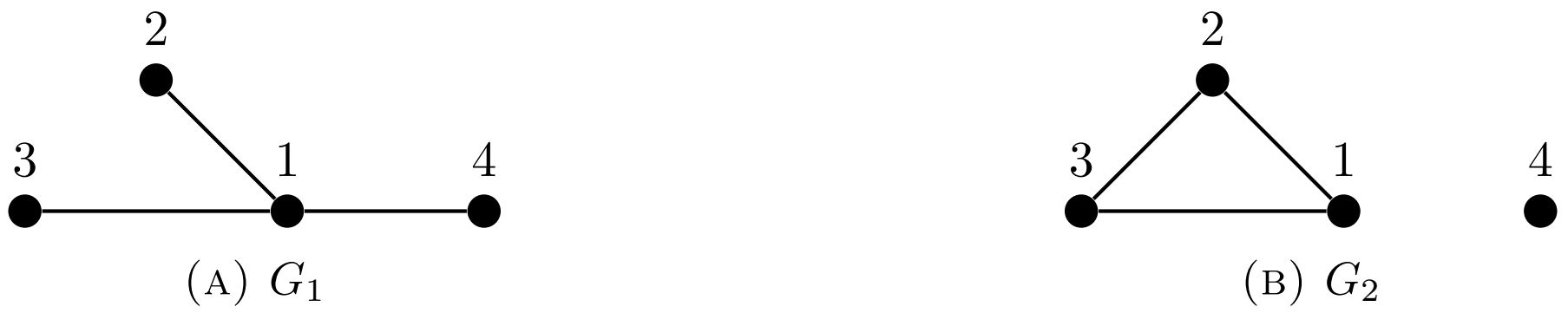

\begin{exam}\label{ex:coloring-complex-stronger}
Let $G_1$ and $G_2$ be the simplicial complexes considered in \cite[Theorem~5.2]{CDS2019} (see Figure \ref{fig:cosimplchrom}).  Their simplicial chromatic polynomials agree:
$
    \chi_c(G_1,t)=\chi_c(G_2,t)
    =t^4-3t^3+2t^2
$
\cite[pp.~738--739]{CDS2019}.  The minimal nonfaces of $G_1$ are
$ 23,\ 24,\ 34,$
all of cardinality two.  Hence $\mathcal G_{G_1}$ is uniform, and $\Delta_{G_1}$ is pure by \cite[Remark~3(ii)]{breuer2012hypergraph}.  The minimal nonfaces of $G_2$ are
$ 14,\ 24,\ 34,\ 123,$
which have two different cardinalities.  Thus $\Delta_{G_2}$ is not pure.  Consequently
$\Delta_{G_1}\not\cong\Delta_{G_2},$
although $\chi_c(G_1,t)=\chi_c(G_2,t)$.
\end{exam}

Thus, for fixed vertex count, the coloring complex carries strictly
more information than the simplicial chromatic polynomial.

\subsection{Dimension, edge spheres, and purity}

Because $\mathcal G_S$ is a clutter, the structural results of \cite{breuer2012hypergraph} translate directly into statements about minimal nonfaces.

\begin{prop}\label{prop:clrcplxdim}
Let $S$ be a simplicial complex on $n$ vertices and set
$
    r=\min\{|F|:F\in\operatorname{mnf}(S)\}.
$
If $\operatorname{mnf}(S)\neq\emptyset$, then
$
    \dim\Delta_S=n-r-1.
$
Equivalently, if the smallest minimal nonface has simplicial dimension $m=r-1$, then
$
    \dim\Delta_S=n-m-2.
$
\end{prop}

\begin{proof}
This is \cite[Remark~3(i)]{breuer2012hypergraph} applied to the hypergraph $\mathcal G_S$.
\end{proof}

For each minimal nonface $F\in\operatorname{mnf}(S)$, let
$
    Q_F
    =\{B_1|\cdots|B_q\in\Delta_S:
      F\subseteq B_i\text{ for some }i\}.
$
Breuer--Dall--Kubitzke call $Q_F$ the \emph{edge sphere} associated to $F$ \cite[Example~4(ii) and Equation~(3)]{breuer2012hypergraph}.  In the present setting it is natural to call it the \textbf{minimal-nonface sphere}.  It is homeomorphic to
$
    S^{\,n-|F|-1},
$
and has exactly
$
    (n-|F|+1)!
$
facets, corresponding to the orderings of the block $F$ together with the remaining singleton blocks.

\begin{prop}\label{prop:coloring-complex-pure}
Let $S$ be a simplicial complex.  Then $\Delta_S$ is pure if and only if all minimal nonfaces of $S$ have the same cardinality.  Equivalently, $\Delta_S$ is pure if and only if the Alexander dual $S^*$ is pure.
\end{prop}

\begin{proof}
The first statement is \cite[Remark~3(ii)]{breuer2012hypergraph}, since $\mathcal G_S$ is a clutter.  For the second, recall that the facets of the Alexander dual $S^*$ are exactly the complements $[n]\setminus F$ of the minimal nonfaces $F$ of $S$; see, for example, \cite{miller2004combinatorial}.  These facets have a common cardinality if and only if the minimal nonfaces do.
\end{proof}

\subsection{The Stanley--Reisner ideal realization}

Breuer--Dall--Kubitzke also interpret hypergraph coloring complexes through the monomial-ideal construction of Herzog--Reiner--Welker \cite{HERZOG1998,breuer2012hypergraph}.  For completeness, let $J\subseteq\mathbf k[x_1,\ldots,x_n]$ be a monomial ideal.  Using the squarefree minimal generators of $J$, one associates a simplicial complex $\Delta_J$ whose $(\ell-1)$-faces are chains
$
    \emptyset\neq A_1\subsetneq A_2\subsetneq\cdots\subsetneq A_\ell\neq[n]
$
for which
$
    \prod_{j\in A_i\setminus A_{i-1}}x_j\in J
$
for at least one $1\leq i\leq\ell+1$, where $A_0=\emptyset$ and $A_{\ell+1}=[n]$; compare \cite[Section~3.1]{breuer2012hypergraph} and \cite{HERZOG1998}.

\begin{prop}\label{prop:coloring-complex-SR}
Let $S$ be a simplicial complex on $[n]$ and let $I_S$ be its Stanley--Reisner ideal.  Then
$
    \Delta_S\cong\Delta_{I_S}.
$
\end{prop}

\begin{proof}
The squarefree minimal generators of $I_S$ are exactly the monomials
$
    x_F=\prod_{i\in F}x_i,
    \qquad F\in\operatorname{mnf}(S).
$
Thus the canonical hypergraph attached to these generators is precisely $\mathcal G_S$.  The monomial-ideal construction of \cite{HERZOG1998}, in the form used for hypergraph coloring complexes in \cite[Section~3.1]{breuer2012hypergraph}, therefore gives
$
    \Delta_{I_S}\cong\Delta_{\mathcal G_S}=\Delta_S
$
by Proposition~\ref{prop:coloring-complex-hypergraph-identification}.
\end{proof}

The simplicial chromatic polynomial also yields combinatorial information about the Stanley-Reisner ring.

\begin{prop}\label{prop:stanley-reisner-homomorph-count}
    Let $S$ be a simplicial complex on $[n]$, and $\mathbf{k}[x_1,...,x_n]/I_S$ its Stanley-Reisner ring over field $\mathbf{k}$. Then the simplicial chromatic polynomial $\chi_c(S,t)$ counts $\mathbf{k}$-algebra homomorphisms $\varphi: \mathbf{k}[x_1,...,x_n]/I_S \to \mathbf{k}^t$ in which the image of every variable $x_i$ is a standard basis vector $e_j = (0,...,0,1,0,...,0)$ which has the $1$ in the $j^{th}$ position.
\end{prop}

\begin{proof}
    Assign to each variable $x_i$ a standard basis vector $e_j$ and extend linearly under addition, multiplication, and scalar multiplication by scalars in $\mathbf{k}$. We wish to determine how many of these $t^n$ distinct assignments yield a well-defined map $\varphi: \mathbf{k}[x_1,...,x_n]/I_S \to \mathbf{k}^t$. Note that if such a map is well-defined, it is a $\mathbf{k}$-algebra homomorphism, because we extended over the three operations that must be preserved.  \\
    Such a map is well-defined exactly when every element in the Stanley-Reisner ideal $I_S$ is sent to 0. If $I_S = \{0\}$, these assignments are all well-defined, so there are $t^n$ many of them. And if $I_S = \{0\}$, then $S$ has no nonfaces, so it is a full simplex, which is the independence complex of the graph of $n$ disjoint vertices $\overline{K}_n$, so $\chi_c(S,t) = \chi_{\overline{K}_n}(t) = t^n$, so the result holds.\\
    So suppose $I_S \neq \{0\}$. Take a monomial $x_{i_1} \cdots x_{i_k} \in I_S$ corresponding to a minimal nonface of $S$. This monomial, being in the ideal $I_S$, must be sent to 0. But for this, it suffices that not all of the variables get sent to the same standard basis vector $e_j$. For if they were all sent to the same $e_j$, then $\varphi(x_{i_1} \cdots x_{i_k}) = \varphi(x_{i_1}) \cdots \varphi(x_{i_k}) = e_j^k = e_j \neq 0$. But if any two of them are sent to distinct basis vectors, then in the image two distinct standard basis vectors are multiplied, yielding a product of 0. Thus, it suffices to ensure that not all vertices in a given minimal nonface get sent to the same standard basis vector.\\
    Thus, such a map being well-defined is equivalent to choosing one of $t$ possibilities for each vertex of $S$, forbidding the same choice for every vertex in a minimal nonface. This is exactly equivalent to coloring the vertices such that no minimal nonface is monochromatic. Thus, such $\mathbf{k}$-algebra homomorphisms are counted by $\chi_c(S,t)$.
\end{proof}

\section{Closing Statements and Further Questions}\label{sec:future}

\textbf{$A_2$-cohomology and the chromatic polynomial.}
The integral rigidity theorem for graph chromatic cohomology
\cite{lowrance2017chromatic} does not extend to hypergraphs.

The following Proposition~\ref{prop:integral-a2-counterexample} gives two
simplicial complexes with identical chromatic polynomials but
different integral $A_2$-cohomology, distinguished by
$\mathbb Z_2$-torsion in bidegree $(1,3)$.

\begin{prop}[Failure of integral $A_2$-rigidity]
\label{prop:integral-a2-counterexample}
Let $A_2=\mathbb Z[x]/(x^2)$, with $\deg x=1$.
For the simplicial complexes $G_1,G_2$ of  Example \ref{ex:coloring-complex-stronger},
$\chi_c(G_1,t)=\chi_c(G_2,t)=t^4-3t^3+2t^2,$ 
but $
H_{A_2}^{1,3}(G_1)\cong\mathbb Z_2,
$ and $ 
H_{A_2}^{1,3}(G_2)=0. $
Consequently, integral $A_2$-chromatic cohomology of hypergraphs,
and of simplicial complexes, is not determined by the chromatic
polynomial.
\end{prop}

\begin{proof}
The equality of the polynomials was established in Example \ref{ex:coloring-complex-stronger}. Let $\mathcal H_i=\mathcal G_{G_i}$ be the corresponding
minimal-nonface hypergraphs. Their edge sets are $E(\mathcal H_1)
=\bigl\{\{2,3\},\{2,4\},\{3,4\}\bigr\},
$ and $E(\mathcal H_2)
=
\bigl\{\{1,4\},\{2,4\},\{3,4\},\{1,2,3\}\bigr\}.
$ 
By Theorem~\ref{thm:simplicial-hypergraph-cohomology}, it suffices
to compute the cohomology of these hypergraphs.

In internal degree $3$, the empty state contributes
$C_{A_2}^{0,3}(\mathcal H_i)\cong\mathbb Z^4$.
Order its basis by the vertex labelled $1$, with each of the other
three vertices labelled $x$.

Each two-vertex hyperedge leaves three connected components,
so its degree-$3$ summand has the single generator
$x\otimes x\otimes x$.
The hyperedge $\{1,2,3\}$ of $\mathcal H_2$ leaves only two
components and therefore contributes nothing in internal degree $3$.
Moreover, every state containing at least two hyperedges has at most
two components in either hypergraph. Thus both degree-$3$ complexes
have the form
$0\longrightarrow\mathbb Z^4
\xrightarrow{\,d^{0,3}\,}
\mathbb Z^3
\longrightarrow0.$

For a two-vertex hyperedge, multiplication is nonzero precisely
when the vertex labelled $1$ is an endpoint of that hyperedge.
All cube signs at the empty state are positive.
With row orders $(23,24,34)$ and $(14,24,34)$, respectively,
the differential matrices are 

$D_1=
\begin{pmatrix}
0&1&1&0\\
0&1&0&1\\
0&0&1&1
\end{pmatrix},
$ and $
D_2=
\begin{pmatrix}
1&0&0&1\\
0&1&0&1\\
0&0&1&1
\end{pmatrix}.
$

The last three columns of $D_1$ have determinant $-2$,
and $D_1$ has a $2\times2$ minor equal to $\pm1$.
Its Smith invariants are therefore $1,1,2$, giving
$\operatorname{coker}D_1\cong\mathbb Z_2$.
The first three columns of $D_2$ form the identity matrix,
so $\operatorname{coker}D_2=0$.
Since $C_{A_2}^{2,3}(\mathcal H_i)=0$, these cokernels are
exactly the claimed cohomology groups.
\end{proof}

\begin{cor}
\label{cor:cp1-integral-counterexample}
Let $G_1,G_2$ be the simplicial complexes of
Proposition~\ref{prop:integral-a2-counterexample}, and let
$X_i=(\mathbb{CP}^{1})_{G_i}.$

Then
$H_c^7(X_1;\mathbb Z)\cong\mathbb Z_2,$ 
 and 
$H_c^7(X_2;\mathbb Z)=0.$

Consequently, the integral compactly supported cohomology of
simplicial configuration spaces for $M=\mathbb{CP}^{1}$
is not determined by the simplicial chromatic polynomial.
\end{cor}

\begin{proof}
Let $\mathcal H_i=\mathcal G_{G_i}$ denote  the minimal-nonface
hypergraphs. Proposition \ref{prop:config-min-reduction} and
Theorem \ref{thm:BG-SS}, together with Remark \ref{rem:SS-consequences}(2), give spectral sequences
converging to $H_c^{p+q}(X_i;\mathbb Z)$, with 
$E_2^{p,2j}\cong H_{A_2}^{p,j}(\mathcal H_i),$
and  $E_2^{p,2j+1}=0.$ All later odd rows vanish as well.

The hypergraphs $\mathcal H_1$ and $\mathcal H_2$ have three
and four edges, respectively. Hence the only potentially
nonzero terms of total degree $7$ are
$(p,q)=(1,6),$ and  $(p,q)=(3,4).$ For $\mathcal H_1$,
Proposition~\ref{prop:integral-a2-counterexample} gives 
$E_2^{1,6}\cong\mathbb Z_2.$ Every two-edge state and the three-edge state have two connected
components. In internal degree $2$, the differential
$C_{A_2}^{2,2}(\mathcal H_1)\cong\mathbb Z^3
\longrightarrow
C_{A_2}^{3,2}(\mathcal H_1)\cong\mathbb Z $
has entries $\pm1$ and is therefore surjective. Thus 
$E_2^{3,4}
\cong H_{A_2}^{3,2}(\mathcal H_1)=0.$ The term $E_2^{1,6}$ has no incoming differential for $r\ge2$,
since its possible source has negative first index.
Its $d_2$ target lies in an odd row, while every $d_r$ target
for $r\ge3$ lies beyond column three. Therefore  $E_\infty^{1,6}\cong\mathbb Z_2.$

For $\mathcal H_2$, the preceding proposition gives
$E_2^{1,6}=0$. Every three-edge state connects all four
vertices, so it contributes a single copy of $A_2$.
Since $A_2$ has no component in internal degree $2$,
$C_{A_2}^{3,2}(\mathcal H_2)=0,$
 and  $E_2^{3,4}=0.$ Thus every term of total degree $7$ vanishes for $\mathcal H_2$. The finite filtration on $H_c^7(X_1;\mathbb Z)$ consequently
has exactly one nonzero associated graded piece,
isomorphic to $\mathbb Z_2$, whereas every associated graded
piece of $H_c^7(X_2;\mathbb Z)$ is zero.
This proves both assertions.
\end{proof}

\textbf{Broken circuits and categorification.}
Whitney's broken-circuit theorem \cite{Whi32} expresses the chromatic polynomial of
a graph as an alternating sum over edge subsets containing no broken circuit.
Generalizations to hypergraphs were obtained by Trinks \cite{Tri14} and
Dohmen--Trinks \cite{DT14}, and Chandler and Sazdanovi\'c constructed a
broken-circuit model for graph chromatic homology theories
\cite{chandler2022broken}. Can one construct a complex indexed by appropriate
broken-circuit-free sets of hyperedges whose cohomology agrees with hypergraph
chromatic cohomology? Through the minimal-nonface correspondence, such a construction
would also give a broken-circuit model for simplicial chromatic cohomology.

\textbf{Matchings and homological structure.}
Proposition~\ref{prop:15} gives the positive expansion
$\chi_c(S,t)=\sum_M(t)_{|V(S)|-w(M)}$, where
$w(M)=\sum_{\sigma\in M}(|\sigma|-1)$ and $M$ ranges over
matchings of $F_{>1}(S)$. For one-dimensional $S$, its
falling-factorial coefficients are the matching numbers, see Corollary~\ref{thm:graph-matching-numbers}.

This expansion has a chain-level counterpart. For distinct
vertices $u,v$ with $\{u,v\}\notin E(\mathcal G)$, write
$\mathcal G/uv=(\mathcal G+uv)/uv$, retaining edge labels.
Separating colorings according to whether $u,v$ have
different or equal colors gives
$$
\chi_{\mathcal G}(t)
=
\chi_{\mathcal G+uv}(t)+\chi_{\mathcal G/uv}(t),
$$
the hypergraph analogue of Read's chromatic reduction
\cite[Theorem~1]{Read68}. 
Proposition~\ref{prop:ses} is degreewise split, so it gives,
with the usual cochain-shift convention, a homotopy equivalence
$$
C_A^*(\mathcal G)
\simeq
\operatorname{Cone}\!\left(
C_A^*(\mathcal G/uv)[-1]
\longrightarrow C_A^*(\mathcal G+uv)
\right).
$$
The two associated graded pieces of this cone are
$C_A^*(\mathcal G+uv)$ and $C_A^*(\mathcal G/uv)$,
with no net cohomological shift.

Starting from $\mathcal G=\mathcal G_S$, one checks that iterating along a reduction
tree, recursively replacing the pieces of each cone by homotopy-equivalent cone models
and concatenating their filtrations, produces a finite filtered model
$X^*\simeq C_A^*(\mathcal G_S)$ with
$$
\operatorname{gr}_F X^*
\simeq
\bigoplus_{\pi\in\Pi_S} C_A^*(K_{|\pi|}).
$$

The filtration degrees of the summands depend on the chosen tree.
No singleton hyperedge occurs: $\mathcal G_S$ has none, and identifying
$u,v$ can create one only if $\{u,v\}$ was already a hyperedge, which
the reduction rule excludes. At each leaf, every pair is a two-vertex
hyperedge, so redundant-hyperedge cancellation in 
Proposition~\ref{prop:hypergraph-min-reduction} reduces the hypergraph
to a complete graph. Each $\pi\in\Pi_S$ determines a unique branch
by choosing contraction when the selected vertices lie in the same
block and edge addition otherwise. The terminal blocks are exactly
those of $\pi$, giving the complete graph $K_{|\pi|}$.

Together with Theorem~\ref{thm:simplicial-hypergraph-cohomology}, this gives, in each
internal degree, a strongly convergent spectral sequence from complete-graph chromatic
cohomology to $H_A^*(S)$. How are the spectral sequences arising from different
reduction trees related? Can one obtain a canonical filtration, and under what
conditions does the spectral sequence degenerate? These questions refine the
homological interpretation of the face-partition and matching expansions.

\section*{Acknowledgements}
This work was partially supported by Simons Foundation grant SFI-MPS-TSM-00026135.

\bibliographystyle{alpha}
\bibliography{biblio}
\end{document}